\documentclass[]{amsart}
\usepackage[english]{babel}
 \usepackage{quiver}
 \usepackage{mathtools}
\usepackage[matrix,arrow]{xy}
\xyoption{all}
\usepackage{amscd,amssymb,amsfonts,amsmath}
\usepackage{amssymb}
\usepackage{graphics}
\usepackage{epsfig}
\usepackage{mathrsfs}
\usepackage{amsmath}
\usepackage{amsthm}
\usepackage{xcolor}
\usepackage{hyperref}

\definecolor{stef}{HTML}{0071BC}
\definecolor{stef1}{HTML}{3FBC9D}

\newcommand{\Supp}{\operatorname{Supp}}

\newcommand{\mult}{\operatorname{mult}}

\newcommand{\cont}{\operatorname{cont}}

\newcommand{\Exc}{\textup{Exc}}

\renewcommand{\phi}{\varphi}

\newcommand{\D}{\Delta}

\newcommand{\bM}{\textbf{M}}
\newcommand{\bN}{\textbf{N}}

\newcommand{\mR}{\mathbb{R}}
\newcommand{\mQ}{\mathbb{Q}}

\newcommand{\cC}{\mathcal{C}}

\newcommand{\cF}{\mathcal{F}}
\newcommand{\cG}{\mathcal{G}}

\newcommand{\cI}{\mathcal{I}}

\newcommand{\cL}{\mathcal{L}}
\newcommand{\cM}{\mathcal{M}}
\newcommand{\cN}{\mathcal{N}}
\newcommand{\cO}{\mathcal{O}}

\newcommand{\cP}{\mathcal{P}}

\newcommand{\F}{\mathcal{F}}
\newcommand{\M}{\mathbf{M}}

\newcommand{\ninv}{\mathrm{ninv}}
\newcommand{\inv}{\mathrm{inv}}
\newcommand{\Q}{\mathbb{Q}}
\newcommand{\R}{\mathbb{R}}

\newcommand{\AFS}[5]{(#1,#2,#3,#4,#5)}

\newtheorem{theorem}{Theorem}[section]
\newtheorem*{theorem*}{Theorem}
\newtheorem{lemma}[theorem]{Lemma}

\newtheorem{remark}[theorem]{Remark}

\newtheorem{proposition}[theorem]{Proposition}

\newtheorem{claim}[theorem]{Claim}

\theoremstyle{definition}
\newtheorem{definition}[theorem]{Definition}

\begin{document}
	
	%\subjclass[2010]{14J45, 14E30}
	%\keywords{Fano manifolds, rational curves}

	\title[MMP for co-rank one adjoint foliated structures on threefolds]{Minimal model program for co-rank one adjoint foliated structures on threefolds}
	
	\renewcommand{\theequation}{{\arabic{section}.\arabic{theorem}.\arabic{equation}}}
    
	\author{Roktim Mascharak}
	\address{Department of Mathematics \newline
		\indent 
		King’s College London, \newline
		\indent Strand, London WC2R 2LS, UK} 
	\email{roktim.mascharak@kcl.ac.uk}
	
	\author{Stefania Vassiliadis}
	\address{Department of Mathematics \newline
		\indent 
		King’s College London, \newline
		\indent Strand, London WC2R 2LS, UK} 
	\email{stefania.vassiliadis@kcl.ac.uk}

	\begin{abstract}
	We develop the minimal model program for corank one adjoint foliated structures on threefolds. As an application we prove a structure theorem for $\mQ$-factorial varieties admitting a Fano foliation. 
	\end{abstract}

	\maketitle
    \tableofcontents
    
    % =============================================================================
%  Introduction

    \section{Introduction}

We work over the field of complex numbers $\mathbb C$.

In recent years, considerable progress has been made in the birational
geometry of foliations, in particular in the development of the minimal
model program (MMP) \cite{brunella,CS,ChaudhuriMascharak2024}. At the same time,
it has become clear that several fundamental results of classical
birational geometry fail for foliations, already on surfaces.
For instance, the canonical ring of a foliation $\cF$ need not be
finitely generated even when $K_\cF$ is nef and big
\cite[Theorem~IV.2.2]{mcq}. Moreover, canonical models of foliated
surfaces of general type with fixed $K_\cF^2$ need not form a bounded
family \cite[Example~4.1]{Pas24}.

One approach to these problems is to study \emph{adjoint foliated
structures} (see Definition~\ref{def: adjoint}). Roughly speaking,
given a foliation $\cF$ on a variety $X$, one considers the divisors
\[
    tK_\cF+(1-t)K_X, \qquad t\in[0,1].
\]
For $t$ close to $1$, this amounts, up to rescaling, to adding a
small multiple of $K_X$ to $K_\cF$. Even such a small perturbation
can restore some of the properties mentioned above. For instance,
Spicer and Svaldi \cite[Theorem~1.3]{ss23} proved that, for
fixed $0<\varepsilon\ll1$, $\varepsilon$-adjoint canonical foliated
pairs $(X,\cF)$ with $X$ a projective klt surface, $\cF$ of rank one
and $K_\cF$ big form a bounded family if $K_\cF+\varepsilon K_X$
is ample and its self-intersection is bounded from above.

Adjoint divisors also provide a natural choice of polarisation in
the study of moduli of foliations. On a surface, for instance, the
self-intersection of $K_\cF+\varepsilon K_X$ depends on $K_X^2$ and
$K_X\cdot K_\cF$ as well as on $K_\cF^2$. In their work on moduli
of foliated surfaces, Spicer, Svaldi and Velazquez require
$K_\cF+\varepsilon(K_X+\Delta)$ to be ample for all sufficiently
small $\varepsilon>0$ as part of their stability condition. They
show that the moduli functor of stable foliated surfaces is
represented by a Deligne--Mumford stack locally of finite type
over $\mathbb C$ \cite[Theorem~1.1]{moduli}.

In higher dimensions, the MMP for adjoint foliated structures has
been developed in the algebraically integrable case
\cite{M70,M7}. In particular, if $X$ is smooth and projective
and $\cF$ is algebraically integrable and log canonical, then
$tK_\cF+(1-t)K_X$ admits a good minimal model whenever it is big
and $t<1$. For rational $t$ its section ring is therefore finitely
generated \cite[Theorem~A]{M7}.

From the point of view of moduli, a difficulty with restricting
to algebraically integrable foliations is that algebraic
integrability need not persist under small deformations.
For $\mathbb{Q}$-Gorenstein families of log Fano pairs over a
normal base, Blum, Liu and Xu \cite{open-unifor} proved that
K-semistability is an open condition. We expect an analogous
openness result for families of adjoint Fano foliated structures.
Algebraic integrability, however, algebraic integrability is neither open nor closed condition in families.

Therefore, in order to be able to tackle moduli problems, it is necessary develop a theory for folaited structures that are not necessarily algebraically integrable. 

We develop the minimal model program for co-rank one adjoint foliated
structures on threefolds without assuming that the foliation is
algebraically integrable. To state the main results, let $X$ be a
threefold, let $\mathcal F$ be a co-rank one foliation
on $X$, and let $B \geq 0$ be an $\mathbb R$-divisor. For
$t\in[0,1]$, we write
\[
    K_t := tK_{\mathcal F}+(1-t)K_X+B.
\]
We state the results here for the usual foliated pair $(\mathcal F,B)$,
with no moduli part. The singularity assumptions refer to the associated
adjoint foliated structure $(X,\mathcal F,B,t)$.

\medskip
\begin{theorem}[Theorem~9.1]\label{MMP1}
Let $(X,\mathcal F,B,t)$ be a $\mathbb Q$-factorial klt
co-rank one adjoint foliated structure on a threefold. Then we can run
a $K_t$-MMP.
\end{theorem}

\begin{theorem}{Theorem B}(Theorem~3.1)\label{MMP2}
    Let $(X,\mathcal F,B,t)$ be a klt co-rank one adjoint
foliated structure on a threefold, and suppose that $B$ is big. If $K_t$ is pseudo-effective, then
$(X,\mathcal F,B,t)$ admits a $\mathbb Q$-factorial good minimal
model.
\end{theorem}

\begin{theorem}{Theorem C}(Theorem 9.2)
\label{MMP3}
    Let $(X,\mathcal F,B,t)$ be a log canonical co-rank one
adjoint foliated structure on a $\mathbb Q$-factorial klt threefold
$X$. Let $A$ be an ample $\mathbb R$-divisor such that
$K_t+A$ is pseudo-effective. Suppose that $C$ is an
$\mathbb R$-divisor on $X$ such that $K_t+A+C$ is nef and
$C\equiv D$ for some effective $\mathbb R$-divisor $D$ for which
$(X,\mathcal F,B+D,t)$ is log canonical. Then we can run a
$(K_t+A)$-MMP with scaling of $C$. Every such MMP terminates
on a $\mathbb Q$-factorial good minimal model for $K_t+A$.
\end{theorem}

\medskip
 As an application of Theorem \ref{MMP3} we prove the following structure theorem for varieties admitting Fano foliation. 
 \begin{theorem}
     Let $\varepsilon \in (0,1)$ and $t \in [0,1)$ be real numbers.
Let $X$ is a $\mathbb{Q}$-factorial threefold, and let
$\cF$ be a co-rank one foliation on $X$. Let $B \geq 0$ be an
$\mR$-divisor on $X$. 
Suppose that the adjoint foliated structure
\[
    \mathfrak{A} \coloneq (X,\cF,B,t)
\]
is $\varepsilon$-lc (resp.\ $\varepsilon$-klt), that its generalised
boundary $B$ is big, and that
\[
    K_t
    = tK_{\cF}+(1-t)K_X+B+
    \sim_{\mR} 0.
\]
Then there exists an effective $\mR$-divisor $\Delta$ on $X$, big,
such that $(X,\Delta)$ is $\varepsilon$-lc
(resp.\ $\varepsilon$-klt) and
\[
    K_X+\Delta \sim_{\mR} 0.
\]
In particular, $X$ is of Fano type.
 \end{theorem}
\medskip
We prove all four theorems in the more general setting where the
adjoint divisor also contains a nef moduli part $\mathbf M$. This
generality is needed in the proof of the MMP, even when the initial
moduli part is zero. One reason is that Bertini's theorem does not in
general allow us to add a general member of a linear system to the
boundary while preserving the required foliated singularities. For
instance, in Theorem~C we can retain the ample divisor $A$ in the
moduli part. This gives the adjoint divisor $K_t+A$ without having to
choose an effective representative of $A$ whose addition to $B$
preserves foliated log canonicity.\\

\noindent\textbf{Difficulties and strategy of the proof}
The main difficulty is that foliated adjunction to an invariant divisor need
not preserve log canonicity in our generality. In the algebraically integrable setting,
adjunction to an invariant boundary component which is a log canonical
place induces a log canonical structure on its normalisation
\cite{ACSS}. This makes it possible to prove the cone
theorem by induction on dimension. For an arbitrary co-rank one
foliation, the foliated different on an invariant surface can be
effective while the resulting surface pair fails to be log canonical.
We therefore cannot apply the surface cone theorem directly to this
pair.

To overcome this difficulty, we reduce the problem of bounding
$K_{\mathfrak{A}_t}$-negative extremal rays on the threefold to that of bounding
negative extremal rays for a generalised log canonical pair on a
surface. For simplicity, when $B=0$, we can bound negative extremal rays respect to $tK_{\mathcal F}+(1-t)K_X$ by the genralised
surface cone theorem involving no foliation.

The interesting case is that of a negative extremal ray with a big
supporting divisor, spanned by a curve $W$ which is a log canonical
centre of a suitable perturbation of the adjoint foliated pair. On a higher model, we take an
invariant exceptional divisor $E$ over $W$. On $E$ we compare the
foliated different $\Theta_E$ with the ordinary different $\Delta_E$
obtained by including the local separatrices in the boundary. 

 The crucial point is that $\Theta_E-\Delta_E$ is a nef on $E$ 
(Claim~7.5). This gives a generalised log
canonical pair on $E$. We run its MMP to produce a rational curve with the required degree bound
(Lemma~7.4). Thus the adjunction argument itself produces a nef part,
even if none is present on $X$.

The absence of algebraic integrability also changes the proof of
Theorem~B. In the algebraically integrable case, the foliation is
induced on a suitable model by a contraction $f\colon X\to Z$. When
the foliated log canonical divisor is $\mathbb R$-linearly equivalent
over $Z$ to the log canonical divisor of a generalised pair, each step
of the foliated MMP can be realised as a step of the MMP for that pair
over $Z$ \cite[Lemma~9.1.3]{CHLX23}. In our setting such a contraction
need not exist. We start instead at $t=1$, where the MMP for co-rank
one foliations on threefolds is available \cite{CS,ChaudhuriMascharak2024}. We then use the MMP for generalised pairs to construct
good minimal models as we decrease $t$.

\medskip
\noindent\textbf{AI declaration.}
All original mathematical ideas in this paper are due to the authors.
ChatGPT~6 and Claude were used to improve the exposition. The authors
take full responsibility for the content and mathematical correctness
of the paper.

\medskip
\noindent\textbf{Acknowledgements.}
We thank Calum Spicer and Paolo Cascini for many valuable conversations, suggestions
and comments. The authors were supported by the Engineering and
Physical Sciences Research Council [EP/S021590/1] and the EPSRC Centre
for Doctoral Training in Geometry and Number Theory (the London School
of Geometry and Number Theory), University College London. This research
was conducted at King's College London, Imperial College London, and
the University of Trento. SV thanks Luis Eduardo Solá Conde and the
University of Trento for their hospitality and for providing a nice 
working environment.

    \section{Preliminaries}
Given a $\mQ$-divisor $\Delta$ on a normal variety $X$, we write $\lfloor\Delta\rfloor$ for the
round-down of $\Delta$ and $\{\Delta\}$ for the fractional part of $\Delta$, i.e. $\{\Delta\} =
\Delta -\lfloor\Delta\rfloor$. A $\mQ$-factorial variety is a normal variety $X$ on which every
divisor is $\mQ$-Cartier. A birational morphism $f :  X\to Y $ between normal
varieties is a birational contraction if $f^{-1}$
does not contract any
divisor.

\begin{definition}
    Let $X \to Z$ be a projective morphism from a normal variety.
    \textit{Linear equivalence}, $\mathbb{Q}$-\textit{linear equivalence},
    $\mathbb{R}$-\textit{linear equivalence}, and \textit{numerical equivalence}
    over $Z$ between two $\mathbb{R}$-divisors $D_1, D_2$ on $X$ are denoted
    respectively by
    \[
        D_1 \sim_{Z} D_2, \quad
        D_1 \sim_{\mathbb{Q},Z} D_2, \quad
        D_1 \sim_{\mathbb{R},Z} D_2, \quad \text{and} \quad
        D_1 \equiv_{Z} D_2.
    \]
    If $Z$ is a point, we usually drop the $Z$.
\end{definition}

% \begin{definition}
% Let $f \colon X \dasharrow Z$ be a dominant map between normal varieties.
% A subvariety $W \subset X$ is called {\em horizontal} with respect to $f$ if $W$ dominates $Z$; if otherwise, $W$ is called {\em vertical} with respect to $f$.
% \end{definition}

\begin{definition}
A {\em contraction} is a surjective proper morphism $f \colon X \to Z$ between normal varieties such that $f_\ast\cO_X=\cO_Z$.
\end{definition}
\begin{definition}
Let $X$ be a normal variety. A \textit{foliation} $\cF \subset T_X$ is a saturated subsheaf of the tangent sheaf of $X$ which is closed under the Lie bracket.
The \textit{rank} of the foliation, denoted by $\text{rnk} \cF$, is the rank of $\cF$ as a sheaf, and its \textit{co-rank} is $\dim X - \text{rnk}\cF.$ A \textit{canonical divisor} of $\cF$ is a divisor $K_\cF$ such that $\mathcal{O}(-K_\cF)\simeq\det(\cF)$. We define the \textit{normal sheaf} $\mathcal{N}_\cF\coloneq q \left(T_X/\cF\right)^{**}$ and the \textit{conormal sheaf} $\mathcal{N}_\cF^*$ as the dual of $\mathcal{N}_\cF$.
\end{definition}
\begin{definition}
Let $\cF$ be a foliation on a normal variety $X$.
A subvariety $W \subset X$ is called {\em $\cF$-invariant} (or {\em invariant by $\cF$}) if for any open subset $U\subset X$ and any section $\delta\in H^0(U,\cF)$, $\delta(\cI_{W \cap U}) \subset \cI_{W \cap U}$, where $\cI_{W \cap U}$ denotes the ideal sheaf of $W\cap U$.
\end{definition}
    
    \begin{definition}\label{D^inv}
	Let $\cF$ be a foliation on a normal variety $X$ and let $D$ be a divisor on $X$. The {\em $\cF$-invariant part of $D$}, denoted $D^{inv}_\cF$, is defined as the part of $D$ with $\cF$-invariant support, and the {\em non-$\cF$-invariant part of $D$}, denoted $D^{n\text{-}inv}_\cF$, is defined as the part of $D$ with no $\cF$-invariant components. 
    \end{definition}

\begin{remark}
Let $\cF$ and $D$ be as in Definition \ref{D^inv}.
    Notice that $D$ uniquely decomposes as $D=D^{inv}_\cF+D^{n\text{-}inv}_\cF$. If there is no risk of confusion, we will drop the dependence on $\cF$ from the notation.    
\end{remark}

\begin{definition}[\cite{druel}, Section 3.2; \cite{CS}, Section 2.3]
Let $X$ be a normal variety and let $\cF$ be a foliation on $X$. Let $\varphi: Y \dashrightarrow X$ be a dominant map and assume that there exist smooth open subsets $U \subset X$
and $V \subset Y$ such that the restriction $\varphi_{|_V} : V \to U$ is a morphism. Denote by $\cF_U$ the restriction of $\cF$ to $U$.
Then the morphism $\cN^*_{\cF_U}\to \Omega^1_U$
induces a morphism $(\varphi_{|_V})^*\cN_{\cF_U} \to \Omega^1_V$, and hence a foliation $\cG_V$ on $V$.
We then extend $\cG_V$ to a foliation on $Y$, which we refer to as the
\textit{induced foliation} on $Y$ by $\varphi$. If $\varphi$ is a morphism, we call the induced foliation the \textit{pull-back foliation}
and denote it by $\varphi^{-1}_*\cF$.
\end{definition}

% Given a foliation $\cF$ on $X$, we obtain a subsheaf of the cotangent sheaf by considering the kernel of 
% \[
% \Omega_X \to \cF^*.
% \]
% Let $\cL$ be this kernel; we then define the conormal sheaf of the foliation as $\cL$ in $\Omega_X$. We denote the conormal sheaf by $N^*_\cF$.
% Hence, on the smooth locus of $X$, a foliation can be described by $1$-forms whose zero loci have codimension at least $2$.

% Consequently, we obtain the following equality of Weil divisors:
% \[
% K_X = K_\cF - N_\cF.
% \]

A \emph{foliated pair} $(\cF,\Delta)$ on $X$ is the data of a foliation $\cF$ on $X$ and an effective $\mR$-divisor $\Delta$ such that $K_{\cF}+\Delta$ is $\mR$-Cartier.
\subsection{Adjoint foliated structures}

Roughly speaking, rather than considering only the canonical divisor $K_\cF$ associated with a foliation $\cF$ on a variety $X$, one considers divisors of the form
\[
tK_\cF + (1-t)K_X,
\]
where $t\in [0,1]$.

We now introduce adjoint foliated structures and some related definitions. 

\begin{definition}[cf.~\cite{ss23}, Section~2.2]
A \emph{foliated triple} $(X,\cF,\Delta)$ consists of a foliation $\cF$ on a normal variety $X$ and an effective $\mathbb{R}$-divisor $\Delta \geq 0$ such that both $K_\cF + \Delta^{n\text{-}inv}_\cF$ and $K_X + \Delta$ are $\mathbb{R}$-Cartier.
\end{definition}

\begin{definition}[Adjoint foliated structures]\cite[Definition 3.6]{M7}
\label{def: adjoint}
An {\em adjoint foliated structure} $\mathfrak{A}_t\coloneqq(X, \mathcal{F}, \Delta, \mathbf{M}, t)/U$ is
the datum of a normal quasi-projective variety $X$ and a projective morphism
$X \to U$, a foliation $\mathcal{F}$ on $X$, an $\mathbb{R}$-divisor $\Delta \geq 0$
on $X$, a \textbf{b}-divisor $\mathbf{M}$ nef$/U$, and a real number $t \in [0,1]$ such
that
$$K_{\mathfrak{A}_t} \coloneq  tK_{\mathcal{F}} + (1-t)K_X + \Delta +
\mathbf{M}_X$$
is $\mathbb{R}$-Cartier. The divisor $K_{\mathfrak{A}_t}$
is called the {\em canonical $\mathbb{R}$-divisor} of the adjoint foliated
structure. Moreover, $X$, $\mathcal{F}$, $\Delta$, $\mathbf{M}$, $t$ are called
the {\em ambient variety}, {\em foliation part}, {\em boundary part},
{\em nef part} (or {\em moduli part}), and {\em parameter} of the adjoint
foliated structure, respectively. The divisor $\Delta + \mathbf{M}_X$ is called the
{\em generalised boundary}.

The adjoint foliated structure $(X, \mathcal{F}, \Delta, \mathbf{M}, t)/U$ is called
\begin{itemize}
    \item {\em NQC} if $\mathbf{M}$ is NQC$/U$, i.e. $\mathbf{M}$ is an
    $\mathbb{R}_{\geq 0}$-combination of nef$/U$ b-Cartier \textbf{b}-divisors;

    \item {\em of general type} if $K_{\mathfrak{A}_t}$
    is big$/U$;

    \item {\em of Fano type} if $-K_{\mathfrak{A}_t}$
    is nef and big$/U$.

\end{itemize}
\end{definition}
\begin{remark}
    When $t = 0$ or $\mathcal{F} = T_X$, the definition of an adjoint foliated structure coincides with the definition of a {\em generalised pair} $(X, \Delta, \mathbf{M})/U$; moreover, if in addition $\mathbf{M} = 0$, then we recover the definition of a {\em pair}
$(X, \Delta)/U$.
Analogously, when $t = 1$, the definition of an adjoint foliated structure coincides with the definition of a {\em generalised foliated quadruple} $(X, \mathcal{F}, \Delta,\mathbf{M})/U$; moreover, if in addition
$\mathbf{M} = 0$, then we recover the definition of a {\em foliated triple} $(\mathcal{F}, \Delta)/U$.
\end{remark}
\begin{remark}
    To simplify the notation, we may write $\mathfrak{A}\coloneqq\mathfrak{A}_t$ if $t$ is clear from the context.
\end{remark}

\subsubsection{Adjoint singularities}

Fix $t\in[0,1]$.
We are interested in studying
the behaviour of an adjoint foliated structure $\mathfrak{A}_t$ under birational modifications.
Therefore, as for classical varieties,
one can study singularities from a birational point of view, \emph{i.e.}
one can measure the singularities of $(X,\cF,\Delta,\mathbf{M})$ in terms of the behaviour of $K_{\mathfrak{A}_t}$ under birational maps.

\begin{definition}\cite[Definition 2.7]{M70}
Let $\mathfrak{A}_t\coloneq(X,\cF,\Delta,\mathbf{M};t)$ be an adjoint foliated structure. Let
\[
h \colon X' \to X
\]
be a birational morphism, and let $\cF' \coloneq  h^{-1}\cF$ denote the induced foliation on $X'$. Define the unique $\mathbb{R}$-divisor $\Delta'$ by the relation
\[
K_{\mathfrak{A}'_t}
=
h^*K_{\mathfrak{A}_t},
\]
where $\mathfrak{A}'_t=(X',\cF',\D',\M,t)$. For any prime divisor $E$ on $X'$, we define the \emph{discrepancy} of $E$ with respect to $(X,\cF,\Delta,\mathbf{M},t)$ by
\[
a(E,\cF,\Delta,\mathbf{M},t)
\coloneq 
-\operatorname{mult}_E(\Delta').
\]
\begin{itemize}
    \item We say that $(X,\cF,\Delta,\mathbf{M},t)$ is \emph{log canonical} (lc) if
\[
a(E,\cF,\Delta,\mathbf{M},t)
\geq
-t\,\varepsilon_{\cF}(E)-(1-t)
\]
for every prime divisor $E$ over $X$.
\item We say that $(X,\cF,\Delta;t)$ is \emph{Kawamata log terminal} (klt) if
\[
a(E,\cF,\Delta,\mathbf{M},t)
>
-t\,\varepsilon_{\cF}(E)-(1-t)
\]
for every prime divisor $E$ over $X$.
\item Let $\varepsilon>0$ be a real number. We say that $(X,\cF,\Delta;t)$ is \emph{$\varepsilon$-klt} (resp. \emph{$\varepsilon$-lc}) if, for every prime divisor $E$ over $X$,
\[
a(E,\cF,\Delta,\mathbf{M},t)
>
-t\,\varepsilon_{\cF}(E)-(1-t)+\varepsilon
\qquad
\left(\text{resp. } \geq -t\,\varepsilon_{\cF}(E)-(1-t)+\varepsilon\right).
\]
If $\D$ is not effective and satisfies one of the conditions above, we add sub to the prefix.
\end{itemize}

\end{definition}
\begin{remark}
\label{rm: equivalence relation}
Two different formulations of adjoint foliated structures have appeared in the literature in recent years:
\begin{enumerate}
    \item
    \[
    K_\cF + \Delta^{\mathrm{n\text{-}inv}} + \varepsilon(K_X+\Delta),
    \qquad \varepsilon \geq 0;
    \]
    \item
    \[
    tK_\cF + (1-t)K_X + B,
    \qquad t\in [0,1].
    \]
\end{enumerate}
In the setting of Definition~\ref{def: adjoint}, for $t \in (0,1]$ and $\varepsilon = \frac{1-t}{t}$, the two formulations are equivalent whenever the boundary in (2) is of the form
\[
B = \Delta^{\mathrm{n\text{-}inv}} + (1-t)\Delta^{\mathrm{inv}}
\]
for some boundary $\Delta$. Indeed, multiplying (1) by $t$ gives exactly $tK_\cF + (1-t)K_X + \Delta^{\mathrm{n\text{-}inv}} + (1-t)\Delta^{\mathrm{inv}}$. This is automatic for {log canonical adjoint foliated structures}, since then every $\cF$-invariant component of $B$ has coefficient at most $1-t$.

The second formulation treats the foliation and the ambient variety on an equal footing, moving from one to the other as $t$ varies, whereas the first is more natural when the foliation is the main object of study.

In the setting of Definition~\ref{def: adjoint}, if one considers log canonical adjoint foliated structures, or adjoint foliated structures with boundaries of the form
\[
 \Delta^{n\text{-}inv} + (1-t)\Delta^{inv},
\]
then the two definitions are equivalent.
\end{remark}

\begin{definition}
    Let $\pi:X\rightarrow U$ be a morphism of normal projective varieties and let $(X,\cF,\Delta,\mathbf{M};t)$ be a log canonical adjoint foliated structure. Let $\phi:X\dashrightarrow Y$ be a rational contraction of normal varieties over $U$.
    \begin{enumerate}
    \item If $\phi$ is birational, $K_{\mathfrak{A}_t}$-non-positive, and $\phi_*(K_{\mathfrak{A}_t})$ is a nef divisor over $U$, we say that $\phi:X\dashrightarrow Y$ is a \textit{weak log canonical model} of $(X,\cF,\Delta,\mathbf{M};t)$ over $U$.
        \item If $\phi$ is birational, $K_{\mathfrak{A}_t}$-negative, and $\phi_*(K_{\mathfrak{A}_t})$ is a nef divisor over $U$, we say that $\phi:X\dashrightarrow Y$ is a \textit{minimal model} of $(X,\cF,\Delta,\mathbf{M};t)$ over $U$.
         \item We say that a log canonical model is a \textit{minimal model} if $\phi_*(K_{\mathfrak{A}_t})$ is semi-ample over $U.$
        \item We say that $\phi:X\dashrightarrow Y$ is the \textit{ample model} of a divisor $D$ on $X$ over $U$ if there is a relatively ample divisor $H$ on $Y$ over $U$ such that if $p:W\rightarrow X$ and $q:W\rightarrow Y$ is a common resolution of $\phi$, then $q$ is a projective contraction and we can write $p^*D\sim_{\mathbb{R},U}q^* H+E$, where $E\geqslant 0$ is the fixed part of the linear system $|p^*D/U|_{\mathbb{R}}$.
    \end{enumerate}
    \end{definition}

 \section{Existence of good minimal models}
 The aim of this section is to prove the existence of good minimal models for log canonical co-rank one adjoint foliated structures on threefolds (Theorem \ref{gmm}).
 \begin{theorem}\label{gmm}
     Let $\mathfrak{A}_t/U$ be a $\mQ$-factorial klt co-rank one
adjoint foliated structure on threefold  with
big$/U$ generalised boundary such that $K_{\mathfrak{A}_t}$ is pseudoeffective$/U$. Then $\mathfrak{A}_t/U$ has a $\mQ$-factorial
good minimal model.
 \end{theorem}

 We first prove some technical lemmas that will be useful for the proof of Theorem \ref{gmm}.

	 \begin{lemma}
     \label{pseff}
     Let $\mathfrak{A}_t/U \coloneq  (X, \cF, B,\mathbf{M}, t)/U$ be a $\mQ$-factorial klt co-rank one  adjoint foliated structure. Suppose that $K_{\mathfrak{A}_t}$ is pseudoeffective. Then $K_{\mathfrak{A}_{t'}}$ is pseudoeffective for all $t'\in[t,1].$	
	 \end{lemma}
     \begin{proof}
         It is enough to prove the statement for $t=1$. Suppose, for the sake of contradiction, that $K_{\mathfrak{A}_1}=K_{\mathcal{F}}+B $ is not pseudoeffective. Then $K_{\mathcal{F}}$ is also not pseudoeffective. By \cite[Theorem $1.2$]{campana}, $K_{{X}}$ is also not pseudoeffective. In particular, $K_{\mathfrak{A}_t}$ is not pseudoeffective, which contradicts our assumption.
     \end{proof}

 % \begin{lemma}\label{ls=lc} \footnote{S: why do we need this. I think it is not needed}
 %     Let $\mathfrak{A}_t/U \coloneq  (X, \cF, B,\mathbf{M}, t)/U$ be a foliated log smooth co-rank one  sub-adjoint foliated structure. Then $(X, \cF, \Supp B^{\text{n-inv}} + (1 -t) \Supp B^{inv},\mathbf{M}, t)$ is lc.
 % \end{lemma}
 % \begin{proof}
 %     Since $(X,\mathcal{F},B)$ is log smooth, \cite[Lemma $3.3$]{CS}  implies $(X,\mathcal{F},\Supp B^{\text{n-inv}})$ is log canonical. Replacing $X$ by a high enough log resolution we may assume $\mathbf{M}$ descents on $X$. Hence $(X,\mathcal{F},\Supp B^{\text{n-inv}},\mathbf{M})$ is log canonical. Since  $(X,B)$ is log smooth, we have that $(X,\Supp B^{\text{n-inv}}+\Supp B^{inv}, \mathbf{M})$ is also lc. Therefore $(X,\mathcal{F}, \Supp B^{\text{n-inv}}+(1-t)\Supp B^{inv},\mathbf{M},t)$ is lc. 
 % \end{proof}
 \begin{lemma}
 \label{3.25}
     Let $\mathfrak{A}_t/U \coloneq  (X, \cF, B,\mathbf{M}, t)/U$ be a sub-lc (resp. sub-klt) co-rank one sub-adjoint foliated structure on a threefold such that $t < 1$. Let $D \geq 0$ be an $\mR$-Cartier $\mR$-divisor on $X$ such that
for any nklt centre $V$ of $\mathfrak{A}_t$, $V \not\subset \Supp D$. Then there exists $\varepsilon>0$ such that $(\mathfrak{A}_t, \varepsilon D)$ is
sub-lc (resp. sub-klt).
 \end{lemma}
 \begin{proof}
    Let $h: W\rightarrow X$ be a foliated log resolution of $(\mathfrak{A}_t,lD)$ for some real number $l$ general in $\mathbb R$.
    Possibly replacing $\mathfrak{A}_t$ with $h^*\mathfrak{A}_t$ and $D$ with $h^*D$, we may assume that $\mathfrak{A}_t$ is foliated log smooth. Let $B$ be the boundary of $\mathfrak{A}_t$. By the definition of adjoint log canonical singularities, for any positive real number $s$, $(\mathfrak{A}_t,sD)$ is lc if and only if
    $$\mult_P(B+sD)\leq t\epsilon_{\mathcal{F}}(P)+(1-t)$$
    for any irreducible component $P$ of $\Supp B 
    \cup \Supp D$. Since $D$ does not contain any lc centre of $\mathfrak{A}_t$, $\mult_PD=0$ if $\mult_PB=t\epsilon_{\mathcal{F}}(P)+(1-t)$. Since there are only finitely many  irreducible components of $\Supp B\cup\Supp D$, the lemma follows.
\end{proof}

  \begin{lemma}
 \label{add A}
     Let $\mathfrak{A}_t/U \coloneq  (X, \cF, B,\mathbf{M}, t)/U$ be a $\mQ$-factorial klt co-rank one
adjoint foliated structure on threefold such that $B + M_X$ is big$/U$ and let $A$ be a nef$/U$ $\mR$-divisor on
$X$. Then there exist two positive rational numbers $\varepsilon, \delta$ and a klt co-rank one adjoint foliated structure $\mathfrak{A}_t'/U= (X, \cF, B'
,(1 - \varepsilon)\mathbf{M}, t)/U,$ such that
\begin{enumerate}
    \item $K_{\mathfrak{A}_t} \sim_{\mR,U} K_{\mathfrak{A}_t'} + \delta A$;
    \item  if $B, A$ and $M_X$ have rational coefficients, then $B'$ has rational coefficients and
    $K_{\mathfrak{A}_t} \sim_{\mQ,U} K_{\mathfrak{A}_t'} + \delta A$
    
\end{enumerate}
 \end{lemma}
 \begin{proof}
     Write $B + M_X \sim_{\mR,U} \tau A + E$ for some $E\geq  0$ and a rational number $0 <\tau \ll 1$.
Moreover, if $B, A$ and $M_X$ have rational coefficients, then we may assume that $B + M_X \sim_{\mQ,U} \tau A + E$ and $E$ is a $\mQ$-divisor. By Lemma \ref{3.25} there exists a rational number
$0 < \varepsilon \ll1$ such that $\mathfrak{A}_t'/U= (X, \cF, B'\coloneq (1-\varepsilon) B +\varepsilon E)
,(1 - \varepsilon)\mathbf{M}, t)/U,$
is klt. We may let $\delta = \tau \varepsilon$.
 \end{proof}
 \begin{proposition}\label{extraction_of_nonklt}
    Let $\mathfrak{A}_t/U\coloneq (X,\mathcal{F},B^{n-inv}+(1-t)B^{inv},\mathbf{M},t)/U$ be a co-rank one klt  adjoint foliated structure on a threefold and $\mathcal{S}$ a finite set of prime divisors over $X$ such that $a(D,\mathfrak{A}_t)\leq 0$ for any $D\in\mathcal{S}$. Then there exists a projective birational morphism $f: Y\rightarrow X$ such that $Y$ is $\mathbb Q$-factorial and the divisors contracted by $f$ are exactly the divisors in $\mathcal{S}$.
\end{proposition}
\begin{proof}
    The proof follows the proof of \cite[Theorem 4.1.]{M7} verbatim, replacing the termination of the MMP for algebraically integrable adjoint foliated structures \cite[Theorem 16.1.4]{CHLX23} with the termination of the MMP for foliated generalised pairs in the co-rank one setting on threefolds \cite[Theorem 1.1]{ChaudhuriMascharak2024}.
\end{proof}
\begin{proposition}\label{prop: eowlm implies eomm}
  Let $\mathfrak{A}_t/U \coloneq  (X, \cF, B,\mathbf{M}, t)/U$ be a klt co-rank one adjoint foliated structure on a threefold. If $\mathfrak{A}_t/U$ has a weak lc model (resp. a semi-ample model), then $\mathfrak{A}_t/U$ has a $\mathbb Q$-factorial minimal model (resp. a $\mathbb Q$-factorial good minimal model).
\end{proposition}
\begin{proof}
As in the proof of \cite[Proposition 4.2.]{M7}, the statement is a direct consequence of Proposition \ref{extraction_of_nonklt}.
\end{proof}

 \begin{theorem}(cf. \cite[Theorem $5.2$]{M7})
 \label{good 1}
     Let $\mathfrak{A}_t\coloneq (X,\cF, B^{\text{n-inv}}+(1-t)B^{inv}, \mathbf{M}+\overline{A},t)/U$ be a co-rank one klt adjoint foliated structure on a $\mQ$-factorial threefold, where $\mathbf{M}$ is nef$/U$ and $A$ is ample$/U$. 
     Assume that $K_{\mathfrak{A}_t}$ is pseudoeffective$/U$. Then $\mathfrak{A}_t $ has a good minimal model$/U$. 
 \end{theorem}

 \begin{proof}
     
        The proof follows the same ideas as the proof of \cite[Theorem $5.2$]{M7}, with slight modifications. By Lemma \ref{pseff}, for any $s\in [t,1]$, $K_{\mathfrak{A}_s}/U$ is pseudoeffective.
     
     Define the following set
     \[\cP\coloneq  \{s\in[t,1]\mid \mathfrak{A}_s/U\text{ has a good minimal model}\}\]

     The aim of this proof is to show that $t\in \cP.$
     Note that $1\in \cP$ by \cite{ChaudhuriMascharak2024}.
     \begin{claim}
         We first show that for $\mu \in (t, 1]$, if $\mathfrak{A}_\mu/U$ has a minimal model, then $$\mathfrak{A}_{\mu-\varepsilon}/U$$ has a good minimal model for all $0<\varepsilon\ll1$.
     \end{claim}
     \begin{proof}
         Let $\varphi:X\dashrightarrow X'$ be a minimal model of $\mathfrak{A}_\mu/U$ and let $\mathfrak{A}_\mu'\coloneq \varphi_*\mathfrak{A}_\mu$. Since $0<\varepsilon\ll1$, 
     \[a(E, \mathfrak{A}_{\mu-\varepsilon})\leq a(E,\mathfrak{A}_{\mu-\varepsilon}')~.\]
     Since $\mathfrak{A}_\mu'$ is nef and $\mathfrak{A}_0$ is a klt generalised pair with big generalised boundary, by \cite[Lemma 4.4]{BZ} we may run a 
     \[\left(K_{\mathfrak{A}'_0}+\frac{\mu-\varepsilon}{\varepsilon}K_{\mathfrak{A}'_\mu}
     \right)-\text{MMP}/U~.\]
     Denote by $\Phi:X'\dashrightarrow X''$ this MMP, which terminates with a good minimal model$/U$ of $(\mathfrak{A}'_0,\frac{\mu-\varepsilon}{\varepsilon}\overline{K_{\mathfrak{A}'_\mu}})/U$.

     We have that
     \[K_{\mathfrak{A}_0'}+\frac{\mu-\varepsilon}{\varepsilon}K_{\mathfrak{A}_\mu'\sim{{\mathbb{R},U}}}\frac{\mu}{\varepsilon}K_{\mathfrak{A}'_{\mu-\varepsilon}}~,\]
     hence $\Phi$ is also a $K_{\mathfrak{A}'_{\mu-\varepsilon}}$-MMP$/U$ and $\Phi_*\mathfrak{A}'_{\mu-\varepsilon}$ is a good minimal model of $\mathfrak{A}'_{\mu-\varepsilon}.$ By \cite[Lemma 3.16.(2)]{M7} we can conclude.
     \end{proof}

     \begin{claim}
         Let $\mu \in [t, 1]$ and suppose that $\mathfrak{A}_s/U$ has a $\mathbb Q$-factorial good minimal model for all $s \in (\mu, 1]$.  We will show that $\mathfrak{A}_\mu/U$ has a $\mathbb Q$-factorial good minimal model.
     \end{claim}
\begin{proof}

Let $N_s\coloneq N_{\sigma}(X/U,\mathfrak{A}_s)$ for any $s\in [\mu,1]$. Since $\mathfrak{A}_{s}/U$ has a good minimal model for any $s\in (\mu,1]$, by \cite[Lemma $3.23$]{M7}, $N_s$ is an $\mathbb{R}$-divisor for any $s\in (\mu,1]$. By \cite[Lemma $3.22$]{M7}, there exist $s_0>\mu$ and a reduced divisor $E$ on $X$ such that $\Supp N_\mu\subset E$ and $\Supp N_s=E$ for any $s\in (\mu,s_0]$.

We let $\phi: X\dashrightarrow X'$ be a $\mathbb Q$-factorial good minimal model of $\mathfrak{A}_{s_0}/U$ and let $\mathfrak{A}'_s\coloneq \phi_*\mathfrak{A}_s$ for any $s\in [0,1]$. By \cite[Lemma $3.20$]{M7}, $E=\Exc(\phi)$. By \cite[Lemma $3.21$]{M7}, $K_{\mathfrak{A}_s'}$ is movable$/U$ for any $s\in [\mu,s_0]$.

Since $K_{\mathfrak{A}'_{s_0}}$ is semi-ample$/U$, we may write $K_{\mathfrak{A}'_{s_0}}=\sum a_iN_i$ where each $a_i>0$ and each $N_i$ is a base-point-free$/U$ divisor. Let $0<\delta_0\ll s_0-\mu$ be a real number such that $a_i\frac{s_0-\delta_0}{\delta_0}>2\dim X$ for any $i$.

We run a $K_{\mathfrak{A}'_{s_0-\delta_0}}$-MMP$/U$ with scaling of an ample$/U$ divisor. Since $\mathfrak{A}'_{s_0}$ is klt, by \cite[Proposition $3.3$]{M70}, $\mathfrak{A}'_0/U$ is a klt generalised pair whose generalised boundary is big$/U$ (note that the exact same proof works in our set-up). Since
$$K_{\mathfrak{A}'_0}+\frac{s_0-\delta_0}{\delta_0}K_{\mathfrak{A}'_{s_0}}\sim_{\mathbb R,U}\frac{s_0}{\delta_0}K_{\mathfrak{A}'_{s_0-\delta_0}},$$
this MMP is also a $(K_{\mathfrak{A}'_0}+\frac{s_0-\delta_0}{\delta_0}K_{\mathfrak{A}'_{s_0}})$-MMP$/U$ with scaling of an ample divisor, and is $K_{\mathfrak{A}'_{s_0}}$-trivial by \cite[Lemma 4.4(3)]{BZ}.  Thus the MMP terminates with a good minimal model $\mathfrak{A}''_{s_0-\delta_0}/U$ of $\mathfrak{A}'_{s_0-\delta_0}/U$. Let $\psi: X'\dashrightarrow X''$ be the induced birational map and let $\mathfrak{A}''_s\coloneq \psi_*\mathfrak{A}'_s$ for any $s\in [0,1]$. Since $K_{\mathfrak{A}'_{s_0-\delta_0}}$ is movable$/U$, by \cite[Lemma $3.20$]{M7}, $\psi$ does not contract any divisor, and $K_{{\mathfrak{A}_t}_{s''}}$
is movable$/U$ for any $s\in [\mu,s_0]$. Since $\psi$ is $K_{\mathfrak{A}'_{s_0}}$-trivial, $K_{\mathfrak{A}''_{s_0}}$ is semi-ample$/U$ and $\mathfrak{A}''_{s_0}$ is klt. By the same proposition, $\mathfrak{A}''_{0}/U$ is a klt generalised pair whose generalised boundary is big$/U$.

We have that $$K_{\mathfrak{A}''_0}+\frac{s_0-\delta_0}{\delta_0}K_{\mathfrak{A}''_{s_0}}\sim_{\mathbb R,U}\frac{s_0}{\delta_0}K_{\mathfrak{A}''_{s_0-\delta_0}}$$
is nef$/U$ and therefore we may
run a
$K_{\mathfrak{A}''_0}$-MMP$/U$ with scaling of $K_{\mathfrak{A}''_{s_0}}$. 
  Let $f_i: X_i\dashrightarrow X_{i+1}$ be the steps of this MMP, with $X_1\coloneq X''$ and scaling constants $\lambda_i$. We claim that this MMP terminates. By \cite[Lemma $3.30$]{M7}, there exists a klt pair $(X'',\Delta'')$ such that $\Delta''$ is big and $K_{X''}+\Delta''\sim_{\mathbb R,U}K_{\mathfrak{A}''_0}$, so the MMP $f_i: X_i\dashrightarrow X_{i+1}$ is also a $(K_{X''}+\Delta'')$-MMP$/U$ with scaling of $K_{\mathfrak{A}''_{s_0}}$. Since $K_{\mathfrak{A}''_{s_0}}$ is semi-ample$/U$, the MMP terminates by \cite[Corollary 1.4.2]{BCHM}.

Let $n$ be the minimal positive integer such that $\lambda_n\leq \frac{\mu}{\delta_0}$. Such an $n$ exists because the MMP terminates. By the definition of the MMP with scaling, if $\mu' = \delta_0\lambda_{n-1}$, the induced birational map $\tau: X''\dashrightarrow \bar X\coloneq X_n$ is a $K_{\mathfrak{A}''_s}$-MMP$/U$ with scaling of $K_{\mathfrak{A}''_{s_0}}$ for any $s\in [\mu,\mu')$. Let $\bar {\mathfrak{A}_t}_s\coloneq \tau_*\mathfrak{A}''_s$ for any $s\in [0,1]$. Since
$$K_{\mathfrak{A}''_0}+\frac{s}{s_0-s}K_{\mathfrak{A}''_{s_0}}\sim_{\mathbb R,U}\frac{s_0}{s_0-s}K_{\mathfrak{A}''_{s}},$$
${\mathfrak{A}}_{s''}/U$ has a klt generalised pair structure with big$/U$ generalised boundary, hence by the base-point-freeness theorem for klt generalised pairs, $K_{\bar{\mathfrak{A}}_{s}}$ is semi-ample$/U$ for any $s\in [\mu,\mu')$. Since $K_{\mathfrak{A}''_s}$ is movable$/U$ for any $s\in [\mu,s_0]$,  by \cite[Lemma $3.20$]{M7}, $\tau$ does not contract any divisor. 

For any $s\in (\mu,\mu')$, let $\mathfrak{A}^s_s/U$ be a good minimal model of $\mathfrak{A}_s/U$, whose existence is guaranteed by our assumption. Let $\phi_s: X\dashrightarrow X^s$ be the induced birational map. By \cite[Lemma $3.20$]{M7}, $\Exc(\phi_s)=\Supp N_s=E$. Thus $X_s$ and $\bar X$ are isomorphic in codimension $1$. Let $p_s: W_s\rightarrow X^s$ and $q_s: W_s\rightarrow\bar X$ be a common resolution and write
$$p_s^*K_{\mathfrak{A}^s_s}=q_s^*K_{\bar{{\mathfrak{A}}_s}}+E_s.$$
Then $E_s$ is exceptional$/X^s$ and exceptional$/\bar X$. Since $K_{\mathfrak{A}^s_s}$ and $K_{\bar{{\mathfrak{A}}_s}}$ are both nef$/U$, by applying the negativity lemma we get that $E_s = 0$ and therefore $\bar{{\mathfrak{A}}_s}/U$ is a weak lc model of $\mathfrak{A}_s/U$ for any $s\in (\mu,\mu')$. Let $p: W\rightarrow X$ and $q: W\rightarrow\bar X$ be a common resolution. Then for any $s\in (\mu,\mu')$,
$$p^*K_{{\mathfrak{A}}_s}=q^*K_{\bar{{\mathfrak{A}}_s}}+F_s$$
for some $F_s\geq 0$. Therefore,
$$p^*K_{\mathfrak{A}_\mu}=\lim_{s\rightarrow \mu^+}p^*K_{{\mathfrak{A}}_s}=\lim_{s\rightarrow \mu^+}(q^*K_{\bar{{\mathfrak{A}}_s}}+F_s)=q^*K_{\bar{{\mathfrak{A}}_{\mu}}}+\lim_{s\rightarrow \mu^+}F_s$$
and $\lim_{s\rightarrow \mu^+}F_s\geq 0$. 

Therefore, $\bar{{\mathfrak{A}}_{\mu}}/U$ is a semi-ample model of ${\mathfrak{A}}_{\mu}/U$. By Proposition \ref{prop: eowlm implies eomm}, ${\mathfrak{A}}_{\mu}/U$ has a $\mathbb Q$-factorial good minimal model. Hence we conclude the proof of the claim.
\end{proof}

Since $1 \in \mathcal P$,  the last two claims imply that $\mathcal P = [t, 1]$. Therefore ${\mathfrak{A}}_{t}/U$ has a $\mathbb Q$-factorial good minimal model.
 \end{proof}

 We will now prove Theorem \ref{gmm}.
 
 \begin{proof}[Proof of Theorem \ref{gmm}]
     By Lemma \ref{add A}, $K_{\mathfrak{A}_t} \sim_\mR K_{\mathfrak{A}_t'} + A$ for some klt co-rank one adjoint foliated structure $\mathfrak{A}_t'/U$ and ample$/U$ $\mR$-divisor $A$. By Remark \ref{rm: equivalence relation}, we can assume that the boundary divisor is of the form $B'^{\text{n-inv}}+(1-t)B'^{inv}$. By Theorem \ref{good 1}, $(\mathfrak{A}'_t,A)/U$ has a good minimal model. Since $K_{\mathfrak{A}_t} \sim_\mR K_{\mathfrak{A}_t'} + A$, $\mathfrak{A}_t/U$ has a good minimal model.
 \end{proof}

 \section{Finiteness of minimal models}
 
 Since we have the existence of good minimal models, we follow the same
line of argument as in \cite{BCHM} to prove the finiteness of models (Theorem \ref{finitness}); for the reader's convenience we will include a sketch of the proof. We will then use it to deduce the termination of the MMP with
scaling (Theorem \ref{termination}).

\begin{definition}\cite[Definition $1.1.4$] {BCHM}\label{polytope}
    Let $X$ be a normal projective threefold equipped with a projective morphism $\pi: X \to U$.  Let $\mathbf{M}= \sum_{i=1}^ka_iM_i$ be an NQC b-divisor on $X$ where $a_i$ are positive real numbers and $\mathbf{M}_i$ are $\mQ$ b-nef divisors over $U$. Let $Span_{\mR}(\mathcal{M})\coloneq \lbrace\sum_{i=1}^{k}a_i\mathbf{M}_i|a_i\in \mR\rbrace$. Let $V$ be a finite-dimensional affine subspace of $\text{WDiv}_{\mR}(X)\times Span_{\mR}(\mathcal{M})$. Fix a $\pi$-ample $\mR$-divisor $A$ on $X$. Let $(X, \cF, B,\mathbf{M}, t)$ be a co-rank one adjoint foliated structure on a threefold. Then we define
    \begin{enumerate}
    
        \item $V_{A}=\lbrace (B,\mathbf{M}+A)| (B,\mathbf{M})\in V\rbrace~;$
        \item $\mathcal{L}_{\pi,A,t}(V)=\lbrace (B,\mathbf{M})\in V_{A}|(X,\cF, B, \mathbf{M},t)=\mathfrak{A}_t \text{ is an lc co-rank one gfq over $U$ and } B\geqslant 0\rbrace~;$ 
        \item $\mathcal{E}_{\pi,A,t}(V)=\lbrace (B,\mathbf{M})\in \mathcal{L}_{\pi,A,t}(V)| K_{\mathfrak{A}_t} \text{ is pseudoeffective over $U$ }\rbrace~;$

        \item Given a birational contraction $\phi:X\dashrightarrow Y$ over $U$, define \[ 
        \mathcal{L}_{\pi,\phi,A}(V)=\lbrace (B,\mathbf{M})\in \mathcal{E}_{\pi,A}(V)| \phi \text{ is a minimal model for $K_{\mathfrak{A}_t}$ over $U$}\rbrace\]
        \item Finally, given a rational map $\psi:X\dashrightarrow Z$ over $U$, we define
        \[
        \mathcal{A}_{\pi,\psi,A,t}(V)=\lbrace (B,\mathbf{M})\in \mathcal{E}_{\pi,A,t}(V)| \psi \text{ is the ample model for $K_{\mathfrak{A}_t}$ over $U$}\rbrace~;
        \]
        \item Given a rational contraction $\phi:X\dashrightarrow Y$ over $U$, we define 
        \[\mathcal{W}_{\phi_i,A,\pi,t}(V)=\{ (B,\mathbf{M})\in \mathcal{L}_{\pi,A,t}(V)\mid \phi \text{ is a weak log canonical model for } K_{\mathfrak{A}_t} \text{ over } U  \}~.\]
    \end{enumerate}

 \end{definition} 

\begin{theorem}[Finiteness of models]
\label{finitness}
    Suppose that $\pi : X \to U$ is a projective morphism between normal quasi-projective varieties and that:
    \begin{itemize}
        \item $X$ is a threefold;
        \item $\cM$ is a tuple of nef$/U$ b-Cartier b-divisors;
        \item  $V$ is a finite-dimensional rational affine subspace of $\text{Weil}_\mathbb{R}(X) \times \text{Span}_\mathbb{R}(\cM)$;
        \item $\cF$ is a co-rank one foliation on $X$;
        \item $t \in [0, 1]$ is a rational number;
        \item $\cC \subset \cL_{\pi,A,t}(V)$ is a rational polytope such that for any $\mathfrak{A} \coloneq  (X, \cF, B,\mathbf{M}, t) \in \cC$,
        $\mathfrak{A}$ is klt and $B + M_X$ is big$/U$.
    \end{itemize}

Then there are finitely many birational maps$/U$ $\phi_i:X\dashrightarrow Y_i$,
$ 1 \leq i \leq k $, satisfying the
following:
\begin{enumerate}
    \item 
    \[\mathcal{C}\cap\mathcal{E}_{\pi,A,t}(V)=\bigcup_i\mathcal{W}_i\]
    where each $\mathcal{W}_i=\mathcal{W}_{\phi_i,A,\pi,t}(V)$
    \item For any $\mathfrak{A} \in \cC$ such that $K_A$ is pseudoeffective$/U$, there exists an index $ 1 \leq j \leq k $ such that $(\phi_j )_*\mathfrak{A}/U$ is a $\mQ$-factorial good minimal model of $\mathfrak{A}/U$;
    \item For any $\mathfrak{A} \in \cC$ and any $\mQ$-factorial minimal model $\mathfrak{A}_Y /U$ of $\mathfrak{A}/U$ with the induced birational map $\phi: X\dashrightarrow Y$, there exists an index $ 1 \leq j \leq k $ such that $\phi_j \circ\phi^{-1}:Y\to Y_j$ is an isomorphism.
\end{enumerate}
\end{theorem}
\begin{proof}
The proof follows the same techniques as in \cite{BCHM}, using Theorem \ref{gmm} in place of the existence of good minimal models.
    We will first prove $(1).$
    By Theorem \ref{gmm}, for every $(B,\mathbf{M})\in\mathcal{C}\cap\mathcal{E}_{\pi,A,t}(V)$ there exists a minimal model, and $\mathcal{E}_{\pi,A}(V)$ is polyhedral. 
    We will proceed by induction on the dimension of $\mathcal{C}\cap\mathcal{E}_{\pi,A,t}(V)$.
    If $\dim\mathcal{C}\cap\mathcal{E}_{\pi,A,t}(V)=0,$ we can conclude; indeed there is nothing to prove.
    From now on we will assume that $\mathcal{C}\cap\mathcal{E}_{\pi,A,t}(V)$ has positive dimension.
    We will divide the proof into two different cases.
    
    \noindent\textbf{Case 1:}\textit{ Suppose there exists $(\Delta_0, \mathbf{M_0}) \in\mathcal{C}\cap\mathcal{E}_{\pi,A,t}(V)$ such that $K_{\mathfrak{A}_0}\sim_{\mR,U} 0.$}
    
    Since $\mathcal{C}\cap\mathcal{E}_{\pi,A,t}(V)$ has positive dimension, there exists $(\Delta, \mathbf{M})\in \mathcal{E}_{\pi,A,t}(V)$ different from $(\Delta_0, \mathbf{M_0}) $. Since $\mathcal{E}_{\pi,A,t}(V)$ is rational polyhedral, there exists $(\Delta,\mathbf{M})\in\partial\mathcal{E}_{\pi,A,t}(V)$ such that
    \[(\Theta,\mathbf{M})=\lambda(\Delta,\mathbf{M})+(1-\lambda)(\Delta_0, \mathbf{M_0})~\]
    for some $0<\lambda\leq1$. 
    Then $K_{\mathfrak{A}_\Theta}\sim_{\mR,U}\lambda K_{\mathfrak{A}_\Delta}$. Therefore they have the same minimal model. By induction, we can conclude that $(\Delta,\mathbf{M})$ has finitely many minimal models. This concludes the proof in this case.

    \noindent\textbf{Case 2:}\textit{ General case.}
    Since $\mathcal{E}_{\pi,A,t}(V)$ is compact, we can work locally in a neighbourhood of a fixed $(\Delta_0,\mathbf{M}_0)\in \mathcal{C}\cap\mathcal{E}_{\pi,A,t}(V).$ Denote such a neighbourhood by $\cC_0$.
    By Theorem \ref{gmm}, let $\varphi:X\dashrightarrow X'$ be a minimal model$/U$ of $K_{\mathfrak{A}_0}$, and let $\pi':X'\to U$ be the induced contraction. Possibly after shrinking $\cC_0$, we can assume that for every $(\Delta,\mathbf{M})\in \cC_0$,  $\varphi$ is $K_{\mathfrak{A}_\Delta}$-non-positive. Since $\varphi$ is non-positive, $\varphi_*(\Delta,\mathbf{M})\in \mathcal{E}_{\pi',\varphi_*A,t}(\varphi_*V)$. By Lemma \ref{add A} we can find an ample $A'$ on $X'$ such that $K_{\mathfrak{A}_t}\sim K_{\mathfrak{A}'}$ where $\mathfrak{A}'=(X',\cF',B'_{X'},\mathbf{M'})$ for all $(B',\mathbf{M})\in\varphi_*(\cC_0)$, where $(B'_{X'},\mathbf{M'})\in \mathcal{E}_{\pi',A',t}(W)$ where $W\subseteq \text{WDiv}_{\mR}(X')$. By replacing $X$ with $X'$, we can assume that $K_{\mathfrak{A}_t}$ is nef. Denote by $\cC_0$ the corresponding polytope.
    By Theorem \ref{gmm}, we can assume that $K_{\mathfrak{A}_t}$ is semi-ample, and let $X\to Z$ be its ample model. Then $K_{\mathfrak{A}_t}\sim_{\mR,Z}0$ and, by the previous case, for all $(\Delta,\mathbf{M})\in \cC_0$ there are finitely many models of $K_{\mathfrak{A}_t}$ over $Z.$

    It remains to prove that there exists a neighbourhood of $(\Delta_0,\mathbf{M_0})$ where every minimal model over $Z$ is also a global minimal model. Once we show this, by the compactness of $\mathcal{C}\cap\mathcal{E}_{\pi,A,t}(V)$, we can conclude that these finitely many minimal models give a partition of $\mathcal{C}\cap\mathcal{E}_{\pi,A}(V)$.

    By the arguments of the above paragraph, we know that for all $(\Delta,\bM)\in \mathcal{C}_0$ there exist finitely many minimal models $\phi_i:X\dashrightarrow Y_i$ of $K_{\overline{\mathfrak{A}_t}}$ over $Z$ where $\overline{\mathfrak{A}_t}=(X,\cF,\Delta,\bM,t)$.
    We claim that we can find a neighbourhood $P_0$ of $(\Delta_0,\bM_0)$ such that for all $(\Delta,\bM)\in P_0$, if $\phi_i:X\dashrightarrow Y_i$ is a minimal model for $K_{\mathfrak{A}_t}$ over $Z$, then it is also a minimal model globally. Indeed, if $(K_{\overline{\mathfrak{A}}^i_t}) \cdot R<0$ for some extremal ray $R$ spanned by a curve which is horizontal over $Z$, then $(K_{\overline{\mathfrak{A}}^i_t}) \cdot R >0$, since $K_{\overline{\mathfrak{A}}^i_t}$ is the pullback of an ample divisor on $Z$. Thus, if $(\Delta,\M)$ is sufficiently close to $(\Delta_0,\M_0)$, $K_{\overline{\mathfrak{A}}^i_t} \cdot R >0$ as well, a contradiction. Hence there are only finitely many minimal models for all $(\Delta,\M)\in P_0$, and by the compactness of $\mathcal{E}_{\pi,A}(V)$ we are done. These finitely many minimal models give rise to the finite partition of $\mathcal{E}_{\pi,A}(V)$, which proves $(1)$.

    We will now prove $(2).$ By Theorem \ref{gmm}, the log canonical model exists. Moreover, from the finiteness of log canonical models, it follows that there can be only finitely many log canonical models $\psi_j:X\dashrightarrow Z_j$ for all $(\Delta,\mathbf{M})\in\mathcal{C}\cap \mathcal{E}_{\pi,A,t}(V)$.\\ 
    It remains to prove $(3).$ If $\mathcal{L}_i\subset \overline{\mathcal{A}_j}$, then the map $f_{i,j}:Y_i\rightarrow Z_j$ is the corresponding semi-ample fibration for some $(\Delta,\mathbf{M})$ inside the boundary of $\overline{\mathcal{A}_j}$ and $\mathcal{L}_i$.
\end{proof}

\section{Qdlt modification}
In this section we prove the existence of qdlt modifications for co-rank one adjoint foliated structures on threefolds.
\begin{definition}[Qdlt]\cite[Definition 3.1]{M70}
\label{def:qdlt}
    We say that an adjoint foliated structure $\mathfrak{A}_t\coloneq (X, \cF, B,\mathbf{M}, t)$ is (sub-)qdlt if the following conditions hold:
    \begin{enumerate}
        \item $t<1~;$
        \item $\mathfrak{A}_t\coloneq (X, \cF, B,\M, t)$ is sub-lc;
        \item $(X, B_X \coloneq  B^{n-inv} +
        \frac{1}{(1-t)}B^{inv}, \M)$ is (sub-)qdlt;
        \item Any lc place of $\mathfrak{A}_t\coloneq (X, \cF, B,\mathbf{M}, t) $ is an lc place of $(X, B_X , \mathbf{M})$.
       
    \end{enumerate}

 In particular, $K_X + B_X + M_X$ is $\mR$-Cartier.

\end{definition}
\begin{theorem}[Existence of a $\Q$-factorial qdlt modification]\label{thm:qdlt-mod}
Let $\AFS{X}{\F}{B}{\M}{t}$ be a co-rank one adjoint foliated structure with
$\dim X = 3$,
and set
\[
  B_t \;\coloneq \; B \wedge \bigl(\Supp B^{\ninv} + (1-t)\,\Supp B^{\inv}\bigr),
\]
where $B^{\ninv}$ and $B^{\inv}$ denote the non-$\F$-invariant and the
$\F$-invariant parts of $B$, respectively. Then there exists a projective birational morphism
\[
  h\colon X' \longrightarrow X
\]
with the following properties. Write $\F'\coloneq h^{-1}\F$, let $\Exc(h)^{\ninv}$ and
$\Exc(h)^{\inv}$ be the non-$\F'$-invariant and $\F'$-invariant parts of
$\Exc(h)$, and set
\[
  B' \;\coloneq \; h_{*}^{-1}B_t + \Exc(h)^{\ninv} + (1-t)\,\Exc(h)^{\inv},
  \qquad
  B_{X'} \;\coloneq \; B'^{\,\ninv} + \tfrac{1}{1-t}\,B'^{\,\inv}.
\]
Then\textup:
\begin{itemize}
  \item[\textup{(1)}] every $h$-exceptional prime divisor is a non-klt place of
        $\AFS{X}{\F}{B}{\M}{t}$\textup;
  \item[\textup{(2)}] $\AFS{X'}{\F'}{B'}{\M}{t}$ is $\Q$-factorial lc, and if
        $\AFS{X}{\F}{B}{\M}{t}$ is lc, then
        $$K_{\AFS{X'}{\F'}{B'}{\M}{t}} = h^{*}K_{\AFS{X}{\F}{B}{\M}{t}}~;$$
  \item[\textup{(3)}] $(X',B_{X'},\M)$ is qdlt\textup; in particular $X'$ is klt\textup;
  \item[\textup{(4)}] every lc place of $\AFS{X'}{\F'}{B'}{\M}{t}$ is an lc place of
        $(X',B_{X'},\M)$.
  
\end{itemize}
\end{theorem}

% ---------------------------------------------------------------------------
\begin{proof}
This proof follows the ideas of \cite[Theorem $3.6$]{M70} with minor changes: we replace the  use of the Property $(\ast)$-modification by a foliated log resolution, and the associated divisor $G$ (of the fibration defining the foliation) by the reduced sum of the invariant part of the exceptional locus. 
We provide an outline of the proof for the convenience of the reader.

\smallskip
\textbf{Step 1.} \textit{In this step we construct a relative dlt model $(\F_Y,B_Y,\M)$ of $(\F,B,\M)$ over $X$.}

Since $\F$ is a co-rank one foliation on the threefold $X$, there is a foliated log resolution
\[
  g\colon W \longrightarrow X
\]
of $(\F,B,\M)$ such that $\F_W\coloneq g^{-1}\F$ is foliated log smooth and
$\Supp(g_{*}^{-1}(B)\bigr)\cup\Exc(g)$ is an SNC divisor, and $\M$ descends to a
nef $\R$-divisor $\M_W$ on $W$. Let $\Exc(g)=\Exc(g)^{\ninv}+\Exc(g)^{\inv}$ be the decomposition of the reduced sum of the exceptional locus of $g$ in terms of
non-$\F_W$-invariant and $\F_W$-invariant parts, and let $B_W\coloneq  g_*^{-1}(B^{\text{\text{n-inv}}}\wedge B)+\Exc(g)^{\ninv}$. As $(W,\F_W,B_W,\M)$ is a dlt gfq, we may run a 
\[
(W,\F_W,B_W,\M)\text{-MMP}/X
\]
which exists and terminates by \cite[Theorem $8.7$]{ChaudhuriMascharak2024}. Let
$\phi\colon W\dashrightarrow Y$ be the above MMP, with induced map $p:Y\rightarrow X$. Then $P_Y=K_{\F_Y}+B_Y+\M_Y$
is nef over $X$; here $\F_Y, B_Y,\M_Y$ denote push-forwards. By \cite{CS}, we have that $(Y,B_Y+p_*^{-1}B^{\inv}+\Exc(p)^{\inv},\M)$ is a g-dlt pair. In particular, $(Y,\F_Y,B_Y+(1-t)(\Exc(p)^{\inv}+p_*^{-1}B^{\inv}),\M,t)$ is lc. Now we define auxiliary divisors which will be used in the next step. Let 
\[
B_Y'\coloneq p^{-1}_*B_t+\Exc(p)^{\ninv}+(1-t)\Exc(p)^{\inv}.
\]
A direct computation shows that $B_Y+(1-t)(\Exc(p)^{\inv}+p_*^{-1}B^{\inv})\geq B'_Y$ and $(B_Y+(1-t)(\Exc(p)^{\inv}+p_*^{-1}B^{\inv})-B'_Y)$ is supported on $\F_Y$-invariant divisors. Let $B_Y''\coloneq \frac{1}{1-t}(B_Y'-tB_Y)$. Then $B_Y+\Exc(p)^{\inv}+p_*^{-1}B^{\inv}\geq B_Y''$ and 
$$B_Y''=B_Y'^{\ninv}+\frac{1}{1-t}B_Y'^{\inv}\geq 0.$$ 
We have that $(\cF,B_Y,\M)$ is F-dlt and $B''_Y-B_Y$ is invariant component of $B'_Y.$

We show that $(Y, B''_Y,\M)$ is a generalised dlt pair. Let $V$ be an lc centre of $(Y,B''_Y,\M)$. As $B''_Y-B_Y$ is supported on $\cF_Y$-invariant divisors, by \cite[Lemma $8.14$]{HD} we have that $V$ is also an lc centre of $(Y,\cF_Y,B_Y,\M)$. This implies that the $K_{W}+B_W+\M$-MMP is an isomorphism along the generic point of $V$. By construction, $(W,B''_W,\M)$ is a generalised dlt pair, where $B''_W$ is the strict transform of $B''_Y$ on $W$. As the MMP is an isomorphism along the generic point of $V$, we have that $(Y,B''_Y,\M)$ is also dlt along the generic point of $V$, hence we conclude. In particular, $(Y',B''_Y,\M)$ is also qdlt.

\smallskip
\textbf{Step 2.}\textit{ In this step we construct a qdlt modification by running a carefully chosen MMP for a generalised pair.}

Regard
\[
  \bN_Y \;\coloneq \; \tfrac{t}{1-t}\,\overline{P_Y}
\]
as a nef b-divisor over $X$. Then we can write
\begin{align*}
    &tK_{\F_Y}+(1-t)K_Y+B'_Y+\M_Y\\
   =&(1-t)((K_{Y}+B''_Y+\M_Y)+\frac{t}{1-t}(K_{\F_Y}+B_Y+\M_Y)\\
   =&(1-t)((K_{Y}+B''_Y+\M_Y+\bN_Y)
\end{align*}
As $P_Y$ is a nef divisor over $X$, $(Y,B''_Y, \M+\bN)$ is a generalised qdlt pair over $X$. We may run a $(Y,\F_Y,B'_Y,\M_Y,t)$-MMP  $\psi$ over $X$, as it is also a $(Y',B''_Y,\M+\bN)$-MMP over $X$. By \cite[Theorem $1.2$]{CT23}, this MMP exists and terminates. Denote by $h:X'\rightarrow X$ the induced map from this $\mathbb{Q}$-factorial minimal model of $(Y,B''_Y,\M_Y+\bN_Y)$.

\smallskip
\textbf{Step 3.} \textit{ In this step we show that $h$ is the required modification.}

(1) The $\mathbb{Q}$-factoriality is clear as $\psi$ is a sequence of steps of an MMP of a
$\mathbb{Q}$-factorial lc generalised pair. 

Next we check the conditions of
Definition~\ref{def:qdlt}.
 
Definition~\ref{def:qdlt}(1): this holds by assumption.
 
Definition~\ref{def:qdlt}(2): $B'$ is the image of $B'_Y$ on $X'$. Since
$B_Y+(1-t)\Exc(p)^{\inv}\geq B'_Y$,
\[
  (Y,\mathcal{F}_Y,B'_Y,\mathbf{M}+t\mathbf{N},t)
\]
is lc. Since $\psi$ is a sequence of steps of a
\[
  (tK_{\mathcal{F}_Y}+(1-t)K_Y+B'_Y+\mathbf{M}_Y+t\mathbf{N}_Y)\text{-MMP}/X,
\]
$(X',\mathcal{F}',B',\mathbf{M}+t\mathbf{N},t)$ is lc, so $(X',\mathcal{F}',B',\mathbf{M},t)$
is lc.
 
Definition~\ref{def:qdlt}(3): Since
\[
  B''_Y=B_Y^{\prime\operatorname{ninv}}+\frac{1}{1-t}B_Y^{\prime\operatorname{inv}},
\]
$B_{X'}$ is the image of $B''_Y$ on $X'$. Since $(Y,B''_Y,\mathbf{P})$ is qdlt and $\psi$
is a sequence of steps of a $(K_Y+B''_Y+\mathbf{P}_Y)$-MMP, $(X',B_{X'},\mathbf{P})$ is
qdlt. Since $\mathbf{P}-\mathbf{M}$ is nef, $(X',B_{X'},\mathbf{M})$ is qdlt.
 
Definition~\ref{def:qdlt}(4): Let $E$ be an lc place of $(X',\mathcal{F}',B',\mathbf{M},t)$.
Then
\begin{align*}
  -t\epsilon_{\mathcal{F}}(E)-(1-t)
  &= a(E,X',\mathcal{F}',B',\mathbf{M},t)\\
  &\geq a(E,X',\mathcal{F}',B',\mathbf{M}+t\mathbf{N},t)\\
  &\geq a(E,Y,\mathcal{F}_Y,B'_Y,\mathbf{M}+t\mathbf{N},t)\\
  &= t\,a(E,\mathcal{F}_Y,B_Y,\mathbf{M}+\mathbf{N})+(1-t)\,a(E,Y,B''_Y,\mathbf{M})\\
  &= t\,a(E,\mathcal{F}_Y,B_Y,\mathbf{M}+\mathbf{N})+(1-t)\,a(E,Y,B''_Y,\mathbf{P})\\
  &\geq -t\epsilon_{\mathcal{F}}(E)-(1-t).
\end{align*}
Therefore, $a(E,Y,B''_Y,\mathbf{P})=-1$ and
\[
  a(E,X',\mathcal{F}',B',\mathbf{M}+t\mathbf{N},t)=a(E,Y,\mathcal{F}_Y,B'_Y,\mathbf{M}+t\mathbf{N},t),
\]
so $E$ is an lc place of $(Y,B''_Y,\mathbf{P})$ and $\psi^{-1}$ is an isomorphism near the
generic point of $\operatorname{centre}_{X'}E$. In particular,
\[
  a(E,X',B_{X'},\mathbf{P})=a(E,Y,B''_Y,\mathbf{P})=-1.
\]
Since $(X',B_{X'},\mathbf{P})$ is qdlt, $\mathbf{P}$ descends to $X'$ near the generic point
of $\operatorname{centre}_{X'}E$. Therefore,
\[
  a(E,X',B_{X'},\mathbf{M})=a(E,X',B_{X'},\mathbf{P})=-1.
\]
Thus $E$ is an lc place of $(X',B_{X'},\mathbf{M})$.
 
Since $(X',B_{X'},\mathbf{M})$ is $\mathbb{Q}$-factorial
qdlt, $X'$ is klt.
 
(2) It follows from the fact that any $p$-exceptional divisor that is not an nklt place of
$(X,\mathcal{F},B,\mathbf{M},t)$ is contained in $\operatorname{Supp}E^{+}$ and is
contracted by $\psi$.
\end{proof}

% As a corollary of the existence of Q-dlt modification we have the following adjunction result.
% \begin{theorem}(c.f. \cite[Theorem 4.1]{M70})
% Let $\mathfrak{A}_t\coloneq  (X,\cF,B,\mathbf{M};t)/U$ be a corank one adjoint foliated structure and $\title{S}$ be a prime divisor on $X$ that is an lc pace for $\mathfrak{A}_t$. Let $S$ be the normalisation of $\title{S}$, and $\mathbf{M}^S\coloneq  M\mid_S$. Then there exists a canonically defined restricted foliation $\cF_S $ on $S$ and a canonically defined $\mR$-divisor $B_S\geq 0$ on $S$ such that
% \[(t K_{\cF}+(1-t)K_X+B+\mathbf{M}_X)\mid_S= t K_{\cF_S}+(1-t)K_S+B_S+\mathbf{M}_S^S~.\]

% \end{theorem}
% \begin{proof}
    
% \end{proof}
\section{Adjunction results}
\begin{lemma}
\label{adjunction}
    Let $(X, \cF, B,\mathbf{M}, t)/U$ be a co-rank one
adjoint foliated structure on threefold and $S$ a prime divisor on $X$ that is an lc place of $(X, \cF, B,\mathbf{M}, t)$.
Let $S^\nu$ be the normalisation of $S$, and $\mathbf{M}^S\coloneq \mathbf{M}_{\mid_S}$. Then there exists a canonically defined $\mR$-divisor $B_S \geq 0$ on $S$ such that
$$(tK_\cF + (1 - t)K_X + B + \mathbf{M}_X){\mid_{S}}=
tK_{S^\nu} + (1 -t)K_{S^\nu} + B_S + \mathbf{M}^S~.$$
\end{lemma}
The proof is a classical adjunction argument, which we include for completeness. 
\begin{proof}
If $t=1,$ then we can conclude by \cite{adjuntion}.
From now on, we assume that $t<1$. To conclude, it is enough to prove the existence of a canonically defined $\mR$-divisor that satisfies our requirements.

 Let $g : W \to X$ be a qdlt modification, which exists by Theorem \ref{thm:qdlt-mod}.
 Write
 \[tK_{\cF_W} + (1 -t)K_W + B_W + \mathbf{M}_W \coloneq g^*
(tK_{\cF} + (1 - t)K_X + B + \mathbf{M}_X ),\]
 where $\cF_W$ is the pull-back foliation on $W$ and $S_W\coloneq h^{-1}S$.
Since $(W, \cF_W , B_W ,\mathbf{M})$ is qdlt, $\mu_{S_W} B^{n-inv}_W=\varepsilon(S_W)$, and $\mu_{S_W} (B^{n-inv}+\frac{1}{1-t}B_W^{inv})=1$. 
By classical adjunction \cite{singularities} and foliated adjunction \cite{adjuntion}, the following hold:
\[
K_{S_W} + B_{S_W,W} + \mathbf{M}^S_{S_W} := \Big(K_W + B^{\mathrm{ninv}}_W + \frac{1}{1-t}B^{\mathrm{inv}}_W + \mathbf{M}_W\Big)\Big|_{S_W}
\]
and
\[
K_{\mathcal{F}_{S_W}} + B_{S_W,\mathcal{F}_W} + \mathbf{M}^S_{S_W} := \big(K_{\mathcal{F}_W} + B^{\mathrm{ninv}}_W + \mathbf{M}_W\big)\big|_{S_W},
\]
where $\mathcal{F}_{S_W}$ is a canonically defined restricted foliation and $B_{S_W,W}$ and $B_{S_W,\mathcal{F}_W}$ are canonically defined $\mathbb{R}$-divisors. We let $B_{S_W} := tB_{S_W,W} + (1-t)B_{S_W,\mathcal{F}_W}$ and let $B_S := (g_S)_*B_{S_W}$, where $g_{S_W}\colon S_W \to S$ is the induced birational morphism.
We conclude that $B_S$ is a canonically defined $\mR$-divisor and satisfies our requirements.
\end{proof}
\section{Cone Theorem}
In this section we will prove the \textit{Cone Theorem} (Theorem \ref{theorem: cone}).

% \begin{lemma}
%     Let $\mathfrak{A}_t\coloneq (X,\cF,B,\mathbf{M},t)$ be a lc adjoint foliated structure with $(X,\cF,B,\mathbf{M},0)$ klt and $(X,\mathcal{F},B^{\text{n-inv}},\mathbf{M},1)$ is lc. Then we have the cone theorem for $K_{\mathfrak{A}}$.
% \end{lemma}
% \begin{proof}
%     Trivial.
% \end{proof}
\begin{theorem}[Cone theorem]
\label{theorem: cone}
      Let $\mathfrak{A}_t\coloneq (X, \cF, B, \mathbf M, t)/U$ be an lc co-rank one adjoint foliated structure on threefold. Then the following hold:

    $$\overline{NE}(X/U)=\overline{NE}(X/U)_{K_{\mathfrak{A}_t}\geq 0}+\sum_{j\in\Lambda}R_j,$$
    where:
    \begin{enumerate} 
    \item Each $R_j$ is spanned by a rational curve $C_j$ such that
    $$0<-K_{\mathfrak{A}_t}\cdot C_j\leq 2\dim X.$$
    \item For any ample $\mathbb{R}$-divisor $A$ on $X$,
    $$\Lambda_A\coloneq \{j\in\Lambda\mid R_j\subset\overline{NE}(X)_{K_{\mathfrak{A}_t}+A<0}\}$$
    is a finite set. 
    In particular, $\{R_j\}_{j\in\Lambda}$ is countable and is a discrete subset of $\overline{NE}(X/U)_{K_{\mathfrak{A}_t}<0}$. 
\end{enumerate}
\end{theorem}
\subsubsection{Length of extremal rays}
The aim of this section is to prove that any exposed extremal ray is spanned by a rational curve of bounded length.

In Lemma \ref{lm: length non big}, we bound the length of an extremal ray when its supporting function is non-big. 
\begin{lemma}
\label{lm: length non big}
    Let $\mathfrak{A}_t\coloneq (X, \cF, B, \mathbf M, t)/U$ be a lc
co-rank one adjoint foliated structure on a threefold such that $t < 1. $ Let $R$ be a $K_{\mathfrak{A}_t}$-negative exposed ray in $\overline{NE}(X/U)$
such that the supporting function $H_R$ of $R$ is not big$/U$. Then $R$ is spanned by a rational
curve $C$ such that
\[0<-K_{\mathfrak{A}_t}\cdot C<6~.\]
\end{lemma}
\begin{proof}
   Since $\mathfrak{A}_t$ is lc, we can write $B$ as $B^{\text{n-inv}}+(1-t)B^{inv}$. Since $R$ is $K_{\mathfrak{A}_t}$-negative, either $R$ is $K_X+B$-negative, or $R$ is $K_\cF+B^{\text{n-inv}}$-negative. If $R$ is $K_X+B$-negative, then we conclude by the classical Bend and Break \cite[Corollary 1.7]{KM98}. If $R$ is $K_\cF+B^{\mathrm{n-inv}}$-negative, then we conclude by \cite[Corollary 2.28]{HD}.
\end{proof}

Next, we deal with the case when the supporting Cartier divisor $H_{R}$ is big. 
\begin{remark}
    We cannot directly mimic the proof in the case of algebraically integrable adjoint foliated structures because of the failure of adjunction. To overcome this issue, we use adjunction on a suitable analytic neighbourhood and solve the problem by running a relative MMP for a generalised lc pair on a surface. 
\end{remark}

\begin{lemma}
\label{lm: length non big}
    Let $\mathfrak{A}=(X, \cF, B, \mathbf M, t)/U$ be a lc
co-rank one adjoint foliated structure on a threefold such that $t < 1. $ Let $R$ be a $K_{\mathfrak{A}_t}$-negative exposed ray in $\overline{NE}(X/U)$
such that the supporting function $H_R$ of $R$ is big$/U$. Then $R$ is spanned by a rational
curve $C$ such that
\[0<-K_{\mathfrak{A}_t}\cdot C<6.\]
\end{lemma}
\begin{proof}
Since $H_R$ is big, we can write it as $H_R\sim_{\mathbb{R},U} A+E$ for some ample$/U$ $\mathbb{R}$-divisor $A$ and some $\mathbb{R}$-divisor $E\geq 0.$ Then $R\cdot E<0,$ hence there exists a prime divisor $S \subset X$ such that $S \cdot R <0$. 

Consider the following set
\[\begin{split}
    \Lambda \coloneq  \{(W_\lambda,\lambda)| \lambda\geq 0, \;W_\lambda\subset X\text{ is a log canonical centre of } (\mathfrak{A}_t, \lambda S) \\
    \text{ with } W_\lambda \subset S \text{ and } R \subset \rm{im} ( \overline{NE}(W_\lambda) \to \overline{NE}(X))\}~.
\end{split}
\]
Note that $\Lambda$ is not empty, since $(S,1)\in \Lambda.$
 Let $(W_{\lambda_0},\lambda_0)$ be a minimal element of $\Lambda$, with respect to set inclusion in the first component. Let $\pi:X'\rightarrow X$ be a foliated log resolution of $(X,B+\lambda S, \mathbf{M},t)$, where $\mathbf{M}$ descends to a nef divisor. We denote with $\mathfrak{A}_t'$  the adjoint foliated structure on $X'$ and let $S'$ be the strict transform of $S$ on $X'$. Then there exist $E_{\lambda_0}, F_{\lambda_0} \geq 0$ exceptional over $X$ with no common components such that $$K_{\mathfrak{A}'_t}+\lambda_0 S'+\sum \tau_i E_i=\pi^*(K_{\mathfrak{A}_t}+\lambda_0 S) +E_{\lambda_0} -F_{\lambda_0}~,$$
 where $\pi(E_{\lambda_0}) \subset \rm{klt}(\mathfrak{A}_t, \lambda_0 S)$ and $\pi (F_{\lambda_0}) \subset \rm{nlc}(\mathfrak{A}_t, \lambda_0 S)$. Following \cite[Step $2$ of the proof of Proposition $5.3$]{M70}, as $R$ is in the lc locus of $(\mathfrak{A}_t,\lambda_0 S)$, we get that $F_{\lambda_0}\cdot R' \geq 0$ for any lift $R' \subset \overline{NE}(X')$ of $R$.\\
 
%      {\color{red}Let $\varphi:X'\dashrightarrow X''$ be a $\mathbb{Q}$-factorial weak lc model for the adjoint structure $(X',\mathcal{F}',B'+\lambda_0S'+\sum \tau_iE_i,\mathbf{M},t)$ over $X$, which exists by Corollary \ref{cor: gmm 2}.
%     Let $\pi'':X''\rightarrow X$ be the induced map.
%      \[\xymatrix{X'  \ar[d]_{\pi} \ar@{-->}[r]^{\varphi}&  X''\ar[dl]^{\pi''} \\
% X & }\]
%     By construction of $\varphi$, $\phi_*E_{\lambda_0}=0$. Let $R''$ be a lift of $R$ in $X''$.  Since $\phi_*F_{\lambda_0}\cdot R'' \geq 0$ then we have that $(K_{\mathfrak{A}''}+\lambda_0S''+\sum\tau_i E''_i+\mathbf{M})\cdot R''<0$
%     }
We will treat the following two cases separately:

     \noindent\textbf{Case 1: $W_{\lambda_0}$ is a divisor in $X$.} 

In this case we know that $\mathrm{Null}(H_R)$ is a divisor and, by construction, $W_{\lambda_0}=S$. We just need to consider the case where $S$ is invariant; otherwise we can conclude by adjunction \cite{adjuntion}.
As $S$ is a minimal lc centre of the adjoint foliated structure $(X,\mathcal{F},B+\lambda_0 S,\mathbf{M},t)$, we can apply Lemma \ref{adjunction} to get 
\[
(K_{\mathfrak{A}_t}+\lambda_0 S)|_{S^{{\nu}}}=K_{S^{\nu}}+\Delta+\mathbf{M}_{S^{\nu}}
\]
Note that $(S^{\nu},\Delta,\mathbf{M})$ may not be generalised lc. However, we get that $(K_{S^{\nu}}+\Delta+\mathbf{M})\cdot \overline{R}<0$, where $\overline{R}$ is an extremal ray of $\overline{NE}(S^{\nu})$ which maps to $R$ in $\overline{NE}(X)$. By construction we have that $H_{\overline{R}}$ is not a big divisor on $S^{\nu}$, which implies $(\Delta+\mathbf{M})\cdot \overline{R}\geq 0$. We get $K_{S^{\nu}}\cdot \overline{R}<0$, and by the cone theorem for surfaces \cite{MMPsurfaces}, we get that $\overline{R}$ is generated by a rational curve class $[\overline{C}]$ which satisfies $$0< -(K_{S^{\nu}}+\Delta+\mathbf{M})\cdot \overline{C}\leq -K_{S^{\nu}}\cdot \overline{C}\leq 4~.$$
In particular, we can conclude in this case that $R$ is generated by a rational curve class $[C]$ which satisfies \[
0<-K_{\mathfrak{A}_t}\cdot C<-(K_{\mathfrak{A}_t}+\lambda_0 S)\cdot C=-(K_{\mathfrak{A}_t}+\lambda_0 S)|_{S^{\nu}}\cdot \overline{C}\leq 4.
\]
 Hence we are done in this case.

    \noindent\textbf{Case 2:  $W_{\lambda_0}$ is a curve.}
 
Let $E$ be the $\pi$-exceptional divisor in $X'$ which surjects onto $W_{\lambda_0}$. Moreover, let $\hat{X'}$ be the completion of $X$ along $E$ and $\hat{\mathcal{F}'}$ be the induced foliation on $\hat{X}'$. We claim that $K_{\hat{\mathcal{F}'}}|_E-(K_{\hat{X}'}+\sum \hat{S}'_i)|_E$ is a nef divisor on $E$, where $\sum \hat{S}'_i$ is the reduced sum of all separatrices (formal or otherwise). We can write 
$K_{\hat{{\mathcal{F}}}}|_E=K_{E}+\Theta_E$
and $(K_{\hat{X}}+\sum \hat{S}'_i)|_E=K_{E}+\Delta_E$, and by \cite[Corollary 3.20]{CS} we know that $\Theta_E-\Delta_E\geq 0$. 
\begin{claim}
    $\Theta_E-\Delta_E $ is a nef divisor on $E$.
\end{claim}
\begin{proof}
    We need to show that for all curves $C\subset E$, $(\Theta_E-\Delta_E)\cdot C\geq 0$. If $E$ is the strong separatrix along $C$, then $(\Theta_E-\Delta_E)\cdot C=0$. Otherwise, let $\hat{S}_j'$ be the strong separatrix along $C$; it has to be contained in the support of $\sum \hat{S}_i'$. Then, $(K_{\hat{\mathcal{F}'}}|_E-(K_{\hat{X}'}+\sum\hat{S}_i')|_E)\cdot C=(K_{\hat{\mathcal{F}'}}|_{\hat{S}_j'}-(K_{\hat{X}'}+\sum\hat{S}_i')|_{\hat{S}_j'})\cdot C$, and by \cite[Corollary $3.20$]{CS}, $m_C(\Theta_{\hat{S}_j'})=m_C(\Delta_{\hat{S}_j'})$. Hence we have that $(\Theta_{E}-\Delta_E)\cdot C=(\Theta_{\hat{S}_j'}-\Delta_{\hat{S}_j'})\cdot C\geq 0$. This proves the claim.
\end{proof}

So, we get that $K_{\hat{\mathcal{F}}}|_E=K_{\mathcal{F}}|_E$ is numerically equivalent to $K_{E}+\Delta_E+\mathbf{J}$, where $\mathbf{J}\coloneq\overline{\Theta_E-\Delta_E}$ is a nef b-divisor. In particular, $(E,\Delta_E,\mathbf{J})$ is a generalised log canonical pair.

Since $(\mathfrak{A}'_t,\lambda_0 S'+\sum \tau_i E_i)$ is lc, by Remark \ref{rm: equivalence relation} we can rewrite the adjoint foliated structure as follows:
$$K_{\mathfrak{A}'_t}+\lambda_0 S'+\sum \tau_i E_i= t(K_{\mathcal{F}'}+E^{\mathrm{n-inv}}+\lambda_0 S'^{\mathrm{n-inv}}+\mathbf{M})+(1-t)(K_{X'}+E+\lambda_0 S'+\mathbf{M})$$
where $E^{\mathrm{n-inv}}$ and $E^{\mathrm{inv}}$ are the reduced sums of the $\pi$-exceptional divisors. As $\mathbf{M}$ descends to $X'$, $(X',E+\lambda_0 S',\mathbf{M})$ is a generalised lc pair, and by adjunction we have that $$(K_{X'}+\lambda_0 S'+E+\mathbf{M})|_E=K_{E}+\Delta'_E+\mathbf{M}^E~,$$
where $(E,\Delta'_E,\mathbf{M}^E)$ is a generalised lc pair \cite{BZ}. By the previous claim, we have that $$(K_{\mathcal{F}'}+E^{\mathrm{n-inv}}+\lambda_0 S'^{\mathrm{n-inv}}+\mathbf{M})|_E\equiv K_{E}+{D'}_E+\mathbf{M}^E+\mathbf{J}~,$$
and $(E,D_E,\mathbf{M}^E+\mathbf{J})$ is a generalised log canonical pair. So, combining everything, we get that $(K_{\mathfrak{A}'_t}+\lambda_0 S'+\sum \tau_i E_i)|_E\equiv_{W_{\lambda_0}} (E_{\lambda_0}-F_{\lambda_0})|_E$ is numerically equivalent to another generalised log canonical pair $(E,\Omega,\mathbf{N})$, where $\Omega\coloneq tD'_E+(1-t)\Delta'_E$ and
$\mathbf{N}\coloneq t\mathbf{J}+\mathbf{M}^E$.

We run a $(K_{E}+\Omega+\mathbf{N})$-MMP, $\psi:E\dashrightarrow \tilde{E}$ over $W_{\lambda_0}$, with the induced pair $(\tilde{E},\tilde{\Omega},\mathbf{N})$. We have that $$K_{\tilde{E}}+\tilde{\Omega}+\mathbf{N}\equiv_{W_{\lambda_0}} -\tilde{F}~ $$ 
where $\tilde{F}$ is  the strict transform of $F_{\lambda}|_{E}$ on $\tilde{E}$. By construction, $\Exc(\psi)=E_{\lambda_0}\mid_E$. 
Since  $R \subset \rm{im} ( \overline{NE}(W_{\lambda_0}) \to \overline{NE}(X))$, there exists a lift $\tilde{R}$ of $R$ in $\overline{NE}(\tilde{E})$. By construction, $F_{\lambda}$ does not surject onto $W_{\lambda_0}$; hence $\tilde{F}$ cannot surject onto $W_{\lambda_0}$. In particular,\[(K_{\tilde{E}}+\tilde{\Omega}+\mathbf{N})\cdot \tilde{\alpha}= -\tilde{F}\cdot \tilde{\alpha}<0 ~\]
for any $\tilde{\alpha}\in \tilde{R}$. 

By the cone theorem for generalised pairs on surfaces \cite{BZ}, $\tilde{R}$ is generated by a rational curve $\tilde{C}$ and $-(K_{\tilde{E}}+\tilde{\Omega}+\mathbf{N})\cdot\tilde{C}\leq 4$. Hence $R$ is generated by a rational curve $C$. 
Indeed, by construction, $\tilde{\pi}_*\tilde{R}=R$, where $\tilde{\pi}:\tilde{E}\to W_{\lambda_0}$, hence rationality follows. 

Now let $i:W_{\lambda_0}\rightarrow X$ be the inclusion, and let $h=i\circ \pi|_E$ and $\tilde{h}=i \circ \tilde{\pi}$. By construction we have that $\tilde{h}^*(K_{\mathfrak{A}_t}+\lambda_0 S)=K_{\tilde{E}}+\tilde{\Omega}+\mathbf{N}+\tilde{F}$. As we have proved $\tilde{F}\cdot \tilde{R}\geq 0$ and $-(K_{\tilde{E}}+\tilde{\Omega}+\mathbf{N})\cdot\tilde{C}\leq 4$, we conclude that $0\leq-\tilde{h}^*(K_{\mathfrak{A}_t}+\lambda_0 S)\cdot \tilde{C}=-(K_{\mathfrak{A}_t}+\lambda_0 S)\cdot \tilde{C}\leq 4$. As $-S\cdot \tilde{C}\geq 0$, we can conclude $-K_{\mathfrak{A}_t}\cdot \tilde{C}\leq 4$
\end{proof}

\subsubsection{Finiteness of extremal rays}
\begin{lemma}
\label{lm: finitness}(cf. \cite[Proposition 5.5]{M70})
    Let  $\mathfrak{A}_t\coloneq (X, \cF, B, \mathbf M, t)/U$ be a log canonical
co-rank one adjoint foliated structure on a threefold such that $t < 1 $.  Let $A$ be an ample$/U$ $\mathbb{R}$-divisor on $X$.
Then there are finitely many $(K_{\mathfrak{A}_t} + A)$-negative extremal rays$/U$.
\end{lemma}
    The proof of Lemma \ref{lm: finitness} follows the proofs of \cite[Proposition 8.4.3]{CHLX23} and \cite[Proposition 5.5]{M70}, with only minor differences.
    \begin{proof}[Proof of Theorem \ref{theorem: cone}] The proof of this theorem follows the ideas of \cite[Theorem 5.1]{M70}, replacing \cite[Proposition 5.2]{M70} with Lemma \ref{lm: length non big}, \cite[Proposition 5.3]{M70} with Lemma \ref{lm: length non big}, and \cite[Proposition 5.5]{M70} with Lemma \ref{lm: finitness}. 

    \end{proof}

\section{Existence of contractions and existence of flips}
We start this section with some preliminary lemmas that will be used in the proof of Theorem \ref{thm: eo flipping and divisorial contraction}.

\begin{lemma}\label{lem: nqc of K+A}
Let $\mathfrak{A}_t\coloneq (X, \cF, B, \mathbf M, t)/U$ be an lc co-rank one adjoint foliated structure on a threefold and $A$ an ample$/U$ $\mathbb{R}$-divisor on $X$.  Let $D$ be a nef$/U$ $\mathbb{R}$-divisor on $X$ such that $D-K_{\mathfrak{A}_t}$ is ample$/U$. Then $D$ is NQC$/U$.
\end{lemma}
\begin{proof}
    The proof follows the proof of \cite[Lemma 6.2]{M7} verbatim, replacing \cite[Theorem 1.3]{M7} with Theorem \ref{theorem: cone}.
\end{proof}
We will use the following result.
\begin{lemma}\cite[Lemma 7.2]{M7}
    \label{perturbation}
    Let $(X, F, B,\mathbf{M})/U$ be a co-rank one lc gfq and $A$ an ample$/U$ $\mR$-divisor on $X.$ Let
    \[\varphi:(X, \cF, B,\mathbf{M})\dashrightarrow (X', \cF', B',\mathbf{M}) \]
be a sequence of steps of a $(K_\cF + B + A +\mathbf{M}_X )$-MMP$/U$, where $B'$ and $A'$ are the images of $B$
and $A$ on $X'$,
respectively. Then there exist a nef$/U$ b-divisor $\mathbf{N}$ and an ample$/U$ $\mR$-divisor $\overline A'$
on $X'$ such that
\begin{enumerate}
     \item $\mathfrak{A}' := (X', \mathcal{F}', \Delta', \mathbf{N}, t)$ is lc, where
          $\mathcal{F}' := \phi_* \mathcal{F}$ and $\Delta' := \phi_* \Delta$;
    \item $\mathbf{N}_{X'} + A' \sim_{\mathbb{R}, U} \mathbf{M}_{X'} + \phi_* A$;
    \item $\mathbf{N} - \mathbf{M}$ is nef$/U$.
\end{enumerate}

\end{lemma}

\begin{theorem}[Existence of contractions]\label{thm: eo flipping and divisorial contraction}
    Let  $\mathfrak{A}_t\coloneq (X, \cF, B, \mathbf M, t)/U$ be a log canonical
co-rank one adjoint foliated structure on a threefold. Let $A$ be an ample$/U$ $\mathbb{R}$-divisor on $X$. Assume that $X$ is klt and that $K_{\mathfrak{A}_t}+A$ is nef and big$/U$. Then $K_{\mathfrak{A}_t}+A$ is semi-ample$/U$. Moreover, the following hold.
    \begin{enumerate}
        \item If $K_{\mathfrak{A}_t}+A$ is Cartier, then $\mathcal{O}_X(n(K_{\mathfrak{A}_t}+A))$ is globally generated$/U$ for any integer $n\gg 0$.
        \item Let $c: X\rightarrow T$ be the contraction$/U$ associated to $K_{\mathfrak{A}_t}+A$. Then $T$ is potentially klt.
        \item Suppose that $K_{\mathfrak{A}_t}+A$ is the supporting function of a $K_{\mathfrak{A}_t}$-negative extremal ray $R$.
\begin{enumerate}
    \item For any integral curve $C$ such that $\pi(C)$ is a point, where $\pi: X\rightarrow U$ is the associated morphism, $c(C)$ is a point if and only if $[C]\in R$.
    \item Let $L$ be a line bundle on $X$ such that $L\cdot R=0$. Then there exists a line bundle $L_T$ on $T$ such that $L\cong c^\ast L_T$.
    \end{enumerate}
    \end{enumerate}
\end{theorem}
\begin{proof}
The proof follows the ideas of the proof of \cite[Theorem 6.3]{M70}.

Since $K_{\mathfrak{A}_t}+A$ is big and nef$/U$, the divisorial part of $\mathbf{B}_+((K_{\mathfrak{A}_t}+A)/U)$ consists of finitely many components. We let $S$ be the support of the divisorial part of  $\mathbf{B}_+((K_{\mathfrak{A}_t}+A)/U)$. Then, possibly replacing $B$ with $B+eS$ and $A$ with $A-eS$ for $0<e\ll 1$, we may assume that $\Supp B$ contains the divisorial part of $\mathbf{B}_+((K_{\mathfrak{A}_t}+A)/U)$.

\medskip

\noindent\textbf{Step 1}. In this step we take a foliated log resolution of $(X,\cF,B,\mathbf{M})$ and we construct auxiliary divisors satisfying certain properties.

Let $g: W\rightarrow X$ be a foliated log resolution of $(X,\cF,B,\mathbf{M},t)$.
Let $\cF_W\coloneq g^{-1}\cF$ and $S_W\coloneq g^{-1}_\ast S$.

Let $E_{1},\dots,E_{m}$ be $g$-exceptional prime divisors. Let $e_i\coloneq -a(E_i,X,\cF,B,\mathbf{M},t)$, $A_W\coloneq g^\ast A$, $\cF_W\coloneq g^{-1}\cF$, and $B_W\coloneq g^{-1}_\ast B$. 
Then we have
$$tK_{\cF_W}+(1-t)K_W+B_W+\sum e_iE_i+\mathbf{M}_W=g^\ast K.$$
Since $(X,\cF,B,\mathbf{M},t)$ is klt, there exists a positive real number $s$ such that for any irreducible component $D$ of $B_W+e_iE_i$, we have
$$\mult_D(B_W+e_iE_i)<t\epsilon_{\cF}(D)+(1-t)-s.$$
In particular, $e_i<t\epsilon_{\cF}(E_i)+(1-t)-s$ for any $i$. Let
$$\widehat B_W\coloneq g^{-1}_\ast (B^{ninv}\vee S^{ninv}+B^{inv}\vee (1-t)S^{inv}).$$
Then
$$\Supp(\widehat B_W-B_W)=S_W.$$

Since $X$ is $\mathbb{Q}$-factorial, there exists a $g$-exceptional $\mathbb{Q}$-divisor $Q\geq 0$ that is anti-ample$/X$ and $\lfloor Q\rfloor=0$. In particular, there exists a real number $0<\tau<\frac{s(1-t)}{2}$ such that $A_W-\tau Q$ is ample$/U$. Let $\mathbf{A}\coloneq \overline{A_W-\tau Q}$.

\medskip

\noindent\textbf{Step 2}. In this step we run a foliated MMP $\phi: W\dashrightarrow Y$.

Let $H\coloneq K_{\mathfrak{A}_t}+A$. By Lemma \ref{lem: nqc of K+A}, $\overline{H}$ is NQC$/U$. We may write $\overline{H}=\sum a_i\overline{H}_i$ such that each $a_i>0$ and each $\overline{H}_i$ is nef$/U$ and $\mathbf{b}$-Cartier. Let $\epsilon_0\coloneq \min\{a_i,1\}$.

Since $$\left(W,\cF_W,\widehat B_W+\sum E_i,\mathbf{M}+\mathbf{A}\right)$$ is foliated log smooth, 
$$\left(W,\cF_W,\widehat{B}_W^{ninv}+\sum \epsilon_{\cF}(E_i)E_i,\mathbf{M}+\mathbf{A}\right)$$
is $\mathbb{Q}$-factorial F-dlt. Let $l\gg\frac{2\dim X}{\epsilon_0}$ be an integer. Since $\overline{H}_W$ is big and nef, by \cite{ChaudhuriMascharak2024}, we may run a 
$$\left(K_{\cF_W}+\widehat{B}_W^{ninv}+\sum \epsilon_{\cF}(E_i)E_i+\mathbf{M}_W+\mathbf{A}_W+l\overline{H}_W\right)\text{-MMP}/U$$ with scaling of an ample divisor, which terminates with a good minimal model$/U$. Moreover, by Theorem \ref{theorem: cone}, this MMP is $\overline{H}_W$-trivial.
  
Let $\phi: W\dashrightarrow Y$ be this MMP, $\cF_Y\coloneq \phi_\ast \cF_W$, and $B_Y,\widehat{B}_Y,E_{i,Y},A_Y,Q_Y,S_Y$ the images of $B_W,\widehat{B}_W,E_{i},A_W,Q_W,S_W$ on $Y$, respectively. Then
$$P_Y\coloneq K_{\cF_Y}+\widehat{B}_Y^{ninv}+\sum\epsilon_{\cF}(E_i)E_{i,Y}+\mathbf{M}_Y+\mathbf{A}_Y+l\overline{H}_Y$$
is semi-ample$/U$. Moreover, by Lemma \ref{perturbation}, there exist an ample $\mathbb{R}$-divisor $A'_Y$ on $Y$ and a nef$/U$ $\mathbf{B}$-divisor $\mathbf{M}'$ such that $\mathbf{M}'_Y+A'_Y=\mathbf{M}_Y+\mathbf{A}_Y$, $\mathbf{M}'-\mathbf{M}$ is nef$/U$, and $$\left(Y,\cF_Y,\widehat{B}_Y^{ninv}+\sum\epsilon_{\cF}(E_i)E_{i,Y},\mathbf{M}'+\mathbf{A}'+l\overline{H}\right) $$ 
is $\mathbb{Q}$-factorial F-dlt, where $\mathbf{A}'\coloneq \overline{A'_Y}$. Then
$$\left(Y,\widehat{B}_Y^{ninv}+\sum\epsilon_{\cF}(E_i)E_{i,Y}+G_Y,\mathbf{M}'+\mathbf{A}'+l\overline{H}\right)$$
is $\mathbb{Q}$-factorial qdlt, so
$$\left(Y,\cF_Y,\widehat{B}_Y^{ninv}+\sum\epsilon_{\cF}(E_i)E_{i,Y}+(1-t)G_Y,\mathbf{M}'+\mathbf{A}'+l\overline{H},t\right)$$
is lc.

\medskip

\noindent\textbf{Step 3}. In this step we show that there exists a natural lc generalised pair structure on $Y$, and run a generalised pair MMP  $\psi: Y\dashrightarrow V$. 

Let $\mathbf{P}\coloneq \overline{P_Y}$.
 Let $\tau_i\coloneq t\epsilon_{\cF}(E_i)+(1-t)$ for each $i$. Then
\begin{align*}
    &tK_{\cF_Y}+(1-t)K_Y+\widehat{B}_Y+\sum \tau_iE_i+\mathbf{M}_Y+\mathbf{A}_Y+l\overline{H}_Y\\
        =&tK_{\cF_Y}+(1-t)K_Y+\widehat{B}_Y+\sum \tau_iE_i+\mathbf{M}'_Y+\mathbf{A}'_Y+l\overline{H}_Y\\
=&tP_Y+(1-t)\bigg(K_Y+\widehat{B}_Y^{ninv}+\frac{1}{1-t}\widehat{B}_Y^{inv}+\sum E_{i,Y}+\mathbf{M}'_Y+\mathbf{A}'_Y+l\overline{H}_Y\bigg).
\end{align*}
Let $\Delta_Y\coloneq \widehat{B}_Y^{ninv}+\frac{1}{1-t}\widehat{B}_Y^{inv}+\sum E_{i,Y}$ and $\mathbf{N}\coloneq \frac{t}{1-t}\mathbf{P}+\mathbf{M}'+l\overline{H}$. Then $(Y,\Delta_Y,\mathbf{N})$ is $\mathbb{Q}$-factorial lc. Since $\mathbf{A}'$ descends to $Y$, we may run a 
$$(K_Y+\Delta_Y+\mathbf{N}_Y+\mathbf{A}'_Y)\text{-MMP}/U$$
which terminates with a good minimal model$/U$. Moreover, this is also a 
$$\left(tK_{\cF_Y}+(1-t)K_Y+\widehat{B}_Y+\sum \tau_iE_i+\mathbf{M}_Y+\mathbf{A}_Y+l\overline{H}_Y\right)\text{-MMP}/U.$$
By Theorem \ref{theorem: cone}, this MMP is $\overline{H}_Y$-trivial. Let $\psi: Y\dashrightarrow V$ be this MMP, $\cF_V\coloneq \psi_\ast \cF_Y$, and $B_V,\widehat{B}_V,E_{i,V},A_V,Q_V,G_V,S_V$ the images of $B_Y,\widehat{B}_Y,E_{i,Y},A_Y,Q_Y,G_Y,S_Y$ on $V$, respectively. Since
$$\left(Y,\cF_Y,\widehat{B}_Y^{ninv}+\sum\epsilon_{\cF}(E_i)E_{i,Y}+(1-t)G_Y,\mathbf{M}+\mathbf{A}+l\overline{H},t\right)$$
is lc,
$$\left(Y,\cF_Y,\widehat{B}_Y+\sum\tau_iE_{i,Y},\mathbf{M}+\mathbf{A}+l\overline{H},t\right)$$
is lc, so
$$\left(V,\cF_V,\widehat{B}_V+\sum\tau_iE_{i,V},\mathbf{M}+\mathbf{A}+l\overline{H},t\right)$$
is lc.

\medskip

\noindent\textbf{Step 4}. In this step we show that the adjoint foliated structure we have constructed on $V$ is a good minimal model$/U$ of an adjoint foliated structure on $W$.

Let 
$$K^V\coloneq tK_{\cF_V}+(1-t)K_V+\widehat{B}_V+\sum\tau_iE_{i,V}+\mathbf{M}_V+\mathbf{A}_V$$
and
$$K^W\coloneq tK_{\cF_W}+(1-t)K_W+\widehat{B}_W+\sum\tau_iE_{i}+\mathbf{M}_W+\mathbf{A}_W.$$
Then $(\psi\circ\phi)_\ast K^W=K^V$. Let $p: \widehat X\rightarrow W$ and $q: \widehat X\rightarrow\bar X$ be a resolution of indeterminacy of $\psi\circ\phi$, and write
$$p^\ast K^W=q^\ast K^V+F$$
for some $\mathbb{R}$-divisor $F$. Then $F$ is exceptional$/V$. Since $\psi\circ\phi$ is $\overline{H}_W$-trivial, we have
$$p^\ast (K^W+l\overline{H}_W)=q^\ast (K^V+l\overline{H}_V)+F$$
and $p^\ast \overline{H}_W=q^\ast \overline{H}_{V}$. 

Since $S$ is the divisorial part of $\mathbf{B}_+(H/U)$, by \cite[Lemma 2.29]{M70}, $S_W\cup\cup_{i=1}^mE_i$ is the divisorial part of $\mathbf{B}_+(\overline{H}_W/U)$. Since  $\psi\circ\phi$ is $\overline{H}_W$-trivial, any divisor contracted by  $\psi\circ\phi$ is either $E_i$ for some $i$, or a component of $S_W$. Thus $\Supp(p_\ast F)\subset S_W\cup\bigcup_{i=1}^mE_i$, so for any component $D$ of $p_\ast F$, we have
\begin{align*}
  -t\epsilon_{\cF}(D)-(1-t)&=a(D,W,\widehat B_W+\sum\tau_iE_i,\mathbf{M}+\mathbf{A},t)\\
  &=a(D,V,\widehat B_V+\sum\tau_iE_{i,V},\mathbf{M}+\mathbf{A},t)-\mult_Dp_\ast F\\
  &\geq -t\epsilon_{\cF}(D)-(1-t)-\mult_Dp_\ast F.
\end{align*}
So $\mult_Dp_\ast F\geq 0$. Since $K^V+l\overline{H}_V$ is nef$/U$, $-F$ is nef$/W$. By the negativity lemma, $F\geq 0$. Therefore,
$$\left(V,\cF_V,\widehat{B}_V+\sum\tau_iE_i,\mathbf{M}+\mathbf{A}+l\overline{H},t\right)/U$$
is a semi-ample model of 
$$\left(W,\cF_W,\widehat{B}_W+\sum\tau_iE_i,\mathbf{M}+\mathbf{A}+l\overline{H},t\right)/U.$$
%\calum{Is this backwards?}\ste{lol}
\medskip

\noindent\textbf{Step 5}. In this step we show that $K_{\mathfrak{A}_t}+A$ is semi-ample$/U$.

Since
$$\tau_i-e_i=t\epsilon_{\cF}(E_i)+(1-t)-e_i>s>\tau,$$
for each $i$, we have
$$\Supp\left(\sum_{i=1}^m(\tau_i-e_i)E_i-\tau Q\right)=\cup_{i=1}^mE_i.$$
Since
$$K^W+l\overline{H}_W=(l+1)g^\ast (K_{\mathfrak{A}_t}+A)+\sum(\tau_i-e_i)E_i-\tau Q+(\widehat{B}_W-B_W),$$
$K_{\mathfrak{A}_t}+A$ is big and nef, and the divisorial part of $\mathbf{B}_+(g^\ast (K+A)/U)$ is $\Supp(\widehat{B}_W-B_W)\cup\cup_{i=1}^mE_i$, by 
\cite[Lemma 2.29]{M70} and \cite[Lemma 2.28]{M70},
we have
$$N_{\sigma}(K^W+l\overline{H}_W/U)=\sum(\tau_i-e_i)E_i-\tau Q+(\widehat{B}_W-B_W).$$
By  
\cite[Lemma 2.27]{M70},
all $E_i$ and all components of $S_W$ are contracted by $\psi\circ\phi$. Therefore, the induced birational map
$$\mu: X\dashrightarrow V$$
does not extract any divisor and contracts all the divisors that are contained in $S$. Thus 
$$\mu_\ast B=\widehat{B}_V=B_V,$$
so $\mu_\ast H=\mu_\ast (K_{\mathfrak{A}_t}+A)=K^V$. Since $\psi\circ\phi$ is $\overline{H}_W$-trivial and $\overline{H}_W=g^\ast H$, $\mu$ is $H$-trivial. Therefore,
$$(g\circ p)^\ast (K_{\mathfrak{A}_t}+A)=q^\ast K^V,$$
so
$$(l+1)(g\circ p)^\ast (K_{\mathfrak{A}_t}+A)=(g\circ p)^\ast (K_{\mathfrak{A}_t}+A+l\overline{H}_X)=q^\ast (K^V+l\overline{H}_V).$$
Since $K^V+l\overline{H}_V$ is semi-ample$/U$, $K_{\mathfrak{A}_t}+A$ is semi-ample$/U$.

\medskip

\noindent\textbf{Step 6.} In this step we prove (1)--(3) and conclude the proof of the theorem.

(1) Since $K_{\mathfrak{A}_t}+A$ is Cartier, $K^V+l\overline{H}_V$ is Cartier and 
$$K^V+l\overline{H}_V=(1-t)(K_V+\Delta_V+\mathbf{N}_V+\mathbf{A}'_V).$$
Thus, by the usual base-point-freeness theorem, we have that 
$$\mathcal{O}_{V}(n(K^V+l\overline{H}_{V}))=\mathcal{O}_{V}(n(l+1)\overline{H}_{V})$$ is globally generated$/U$ for any integer $n\gg 0$. Since $\psi\circ\phi$ is $\overline{H}_W$-trivial, $(V,\Delta_V,\mathbf{N}+\frac{1}{1-t}\overline{H}+\mathbf{A}')$ is lc, $K^V+(l+1)\overline{H}_{V}$ is Cartier, and 
$$K^V+(l+1)\overline{H}_{V}=(1-t)\left(K_V+\Delta_V+\mathbf{N}_V+\frac{1}{1-t}\overline{H}_V+\mathbf{A}'_V\right).$$
Thus, by the usual base-point-freeness theorem, we have that
$$\mathcal{O}_{V}(n(K^V+(l+1)\overline{H}_{V}))=\mathcal{O}_{V}(n(l+2)\overline{H}_{V})$$ is globally generated$/U$ for any integer $n\gg 0$. Since $l+1$ and $l+2$ are coprime, 
$\mathcal{O}_{V}(n\overline{H}_{V})$
is globally generated$/U$ for any integer $n\gg 0$, hence $$\mathcal{O}_{X}(n\overline{H}_X)=\mathcal{O}_{X}(n(K_{\mathfrak{A}_t}+A))$$
is globally generated$/U$ for any integer $n\gg 0$. This implies (1).

(2) By \textbf{Step 5}, $K_{\mathfrak{A}_t}+A$ defines a contraction $c: X\rightarrow T$ and there exists a contraction $c_V: V\rightarrow T$ defined by $K^V+l\overline{H}_V$. Then $c_V$ is also defined by $K_V+\Delta_V+\mathbf{N}_V+\mathbf{A}'_V$. 

Since $V$ is $\mathbb{Q}$-factorial, by \cite[Lemma 3.4]{HL20}, there exists a klt pair $(V,D_V)$ such that
$$K_V+D_V\sim_{\mathbb R,U}K_V+\Delta_V+\mathbf{N}_V+\mathbf{A}'_V,$$
and $c_V$ is also defined by $K_V+D_V$. Therefore, $(T,D_T\coloneq (c_V)_\ast D_V)$ is klt, so $T$ is potentially klt.

(3.a) It holds by construction.

(3.b) By assumption, $L-K_{\mathfrak{A}_t}$ is ample$/T$. By (1), $\mathcal{O}_X(nL)$ is globally generated$/T$ for any integer $n\gg 0$. Thus $nL=\cont_R^\ast L_{n,T}$ and  $(n+1)L=\cont_R^\ast L_{n+1,T}$ for some line bundles $L_{n,T}$ and $L_{n+1,T}$. We may let $L_T\coloneq L_{n+1,T}-L_{n,T}$.
\end{proof}

\begin{proposition}\label{prop: q-factoriality preserved for divisorial contraction}
 Let $(X,\cF,B,\mathbf{M},t)/U$ be an lc co-rank one adjoint foliated structure on a threefold such that $X$ is $\mathbb{Q}$-factorial klt. Let $K_{\mathfrak{A}_t}\coloneq K_{(X,\cF,B,\mathbf{M},t)}$ and let $\cont_R: X\rightarrow T$ be the contraction of a $K_{\mathfrak{A}_t}$-negative extremal ray $R$. Assume that $\cont_R$ is a divisorial contraction. Then:
 \begin{enumerate}
     \item the exceptional locus of $\cont_R$ is irreducible;
    \item $T$ is $\mathbb{Q}$-factorial; and 
    \item $\rho(X/U)=\rho(T/U)+1$.
 \end{enumerate}
\end{proposition}
\begin{proof}
The proof of this result follows the proof of \cite[Proposition 6.4]{M70} verbatim. 
\end{proof}
\begin{theorem}[Existence of flips]
\label{existence of flip}
     Let $(X,\cF,B,\mathbf{M},t)/U$ be an lc co-rank one adjoint foliated structure on a threefold such that $X$ is $\mathbb{Q}$-factorial klt. Let $K_{\mathfrak{A}_t}\coloneq K_{(X,\cF,B,\mathbf{M},t)}$ and let $\cont_R: X\rightarrow T$ be the contraction of a $K_{\mathfrak{A}_t}$-negative extremal ray $R$. Assume that $f\coloneq \cont_R$ is a small contraction. Then:
     \begin{enumerate}
         \item The flip $f^+:X^+\to T$ of $f$ exists. 
         \item If $X$ is $\mQ$-factorial, then $X^+$ is $\mQ$-factorial and $\rho(X/U) = \rho(X^+/U)~.$
     \end{enumerate}
\end{theorem}
\begin{proof}
    This follows from Theorem \ref{gmm}.
\end{proof}
\section{Existence and termination of the MMP with scaling}
\begin{theorem}[Existence of MMP]
Let $\mathfrak{A}\coloneq (X, \cF, B,\mathbf{M}, t)/U$ be a $\mQ$-factorial klt co-rank one adjoint foliated structure on a threefold $X$. Then we may run a $K_{\mathfrak{A}_t}$-MMP$/U$.
\end{theorem}
\begin{proof}
    As in classical proofs (see \cite{KM98} for more details), this follows from Theorem \ref{theorem: cone}, Theorem \ref{thm: eo flipping and divisorial contraction} and Theorem \ref{existence of flip}.
\end{proof}

\begin{theorem}[Termination of MMP with scaling]
\label{termination}
Let $\mathfrak{A}/U \coloneq  (X, \cF, B,\mathbf{M}, t)/U$ be a $\mQ$-factorial NQC lc co-rank one adjoint foliated structure such that $X$ is a klt threefold, let $A$ be an ample$/U$ $\mR$-divisor, and let
$C \equiv_{U} D+\mathbf{N}_X$ be an $\mR$-divisor on $X$ such that $K_{\mathfrak{A}_t}+A+C$ is nef$/U$, $(X, \cF, B+D,\mathbf{M}+\mathbf{N}, t)$
is lc, and $\mathbf{N}$ is NQC$/U$. Assume that $K_{\mathfrak{A}_t} + A$ is pseudoeffective$/U$.
Then we may run a $K_{\mathfrak{A}_t} + A$-MMP$/U$ with scaling of $C$, and any such MMP terminates
with a $\mQ$-factorial good minimal model of  $(X, \cF, B,\mathbf{M}+\mathbf{A}, t)/U$.
    
\end{theorem}
\begin{proof}
    The proof of the theorem follows from classical techniques, \textit{cf.} \cite{BCHM}. The main tools are Theorem \ref{finitness}, Theorem \ref{gmm} and the negativity lemma. 
    
\end{proof}
\section{Applications to Fano foliated structure}
\begin{lemma}\label{pr: sing underlying}
Let $X$ be a normal projective $\mQ$-factorial threefold, let $\cF$ be a rank one foliation on $X$, let $\Delta$ be a boundary, and let $t\in[0,1)$ and $\gamma\geq0$. If $\mathfrak{A}_t=(X,\cF,\Delta,\bM;t)$ is $\gamma$-lc, then $(X,\Delta,\bM)$ is $\gamma$-lc.
\end{lemma}

\begin{proof}
We need to see that for any prime divisor $E$ over $X$,  $a(E,X,\Delta)\geq-1+\gamma$.

Let $g\colon W\to X$ be an F-dlt modification of $(\cF,\Delta^{\mathrm{n\text{-}inv}})$. Write
\[K_{\cF_W}+g^{-1}_*\Delta^{\mathrm{n\text{-}inv}}+\sum_i\varepsilon(E_i)E_i+F=g^*(K_\cF+\Delta^{\mathrm{n\text{-}inv}}),\]
where the $E_i$ are the $g$-exceptional curves and $F\geq0$ is $g$-exceptional. Set $\Theta_W\coloneqq g^{-1}_*\Delta^{\mathrm{n\text{-}inv}}+\sum_i\varepsilon(E_i)E_i$.
Since $(\cF_W,\Theta_W)$ is F-dlt, the foliation $\cF_W$ is non-dicritical. If $E$ is exceptional over $X$, then
\[a(E,\mathfrak{A}_t)=t\,a(E,\cF,\Delta^{\mathrm{n\text{-}inv}})+(1-t)\,a(E,X,\Delta).\]

We will treat the following cases separately:
\begin{enumerate}
    \item $E$ is a divisor on $X$;
    \item $E=E_i$ for some $i$;
    \item $E$ is exceptional over $W$.
\end{enumerate}
\textbf{Case 1:} \textit{$E$ is a divisor on $X$.}
The coefficient of $E$ in $\Delta^{\mathrm{n\text{-}inv}}+(1-t)\Delta^{\mathrm{inv}}$ is $(t\varepsilon(E)+(1-t))\operatorname{mult}_E\Delta$. Since $\mathfrak{A}_t$ is $\gamma$-lc, we get $-(t\varepsilon(E)+(1-t))\operatorname{mult}_E\Delta\geq-(t\varepsilon(E)+(1-t))+\gamma$. Hence $\operatorname{mult}_E\Delta\leq1-\frac{\gamma}{t\varepsilon(E)+(1-t)}\leq1-\gamma$.

\noindent\textbf{Case 2:}\textit{$E=E_i$ for some $i$.}
Then $a(E,\cF,\Delta^{\mathrm{n\text{-}inv}})=-\varepsilon(E)-\operatorname{mult}_EF\leq-\varepsilon(E)$. Since $\mathfrak{A}_t$ is $\gamma$-lc,
\[-t\varepsilon(E)-(1-t)+\gamma\leq-t\varepsilon(E)+(1-t)\,a(E,X,\Delta),\]
so $a(E,X,\Delta)\geq-1+\gamma/(1-t)\geq-1+\gamma$.

\noindent\textbf{Case 3:}\textit{ $E$ is exceptional over $W$.}
Let $Q\in W$ be its centre. Since $\cF_W$ is non-dicritical, $E$ is invariant, so $\varepsilon(E)=0$. Define $\Delta_W$ by $K_W+\Delta_W\coloneqq g^*(K_X+\Delta)$, so that $\Delta_W=g^{-1}_*\Delta-\sum_ia(E_i,X,\Delta)E_i$. 
We claim that $\Theta_W+\sum_iD_i\geq\Delta_W$ near $Q$, where $\sum_iD_i$ is the sum of the separatrices of $\cF_W$ through $Q$:
\begin{enumerate}
\item the non-invariant components of $g^{-1}_*\Delta$ have the same coefficient in $\Theta_W$ and in $\Delta_W$;
\item a non-invariant $E_i$ has coefficient $\varepsilon(E_i)=1$ in $\Theta_W$, and $-a(E_i,X,\Delta)\leq1$ by Case~2;
\item each invariant component of $\Delta_W$ through $Q$ is a separatrix of $\cF_W$ at $Q$, so it appears in $\sum_iD_i$ with coefficient $1$, while its coefficient in $\Delta_W$ is at most $1$ by Cases~1 and~2.
\end{enumerate}
By \cite[Lemma 8.9]{HD} and this claim, we obtain
\begin{align*}
a(E,\cF,\Delta^{\mathrm{n\text{-}inv}})&\leq a(E,\cF_W,\Theta_W)=a(E,\cF_W)-\operatorname{mult}_E\Theta_W\\
&\leq a(E,W,\sum_iD_i)+1-\operatorname{mult}_E\Theta_W=a(E,W,\Theta_W+\sum_iD_i)+1\\
&\leq a(E,W,\Delta_W)+1=a(E,X,\Delta)+1~.
\end{align*}
 Then,
\[-(1-t)+\gamma\leq a(E,\mathfrak{A}_t)\leq t\big(a(E,X,\Delta)+1\big)+(1-t)\,a(E,X,\Delta)=a(E,X,\Delta)+t,\]
so $a(E,X,\Delta)\geq-1+\gamma$.
\end{proof}
\begin{theorem}\label{log fano}
Let $\varepsilon \in (0,1)$ and $t \in [0,1)$ be real numbers.
Let $X \to U$ be a projective morphism of normal quasi-projective
varieties, where $X$ is a $\mathbb{Q}$-factorial threefold, and let
$\cF$ be a co-rank one foliation on $X$. Let $B \geq 0$ be an
$\mR$-divisor on $X$, and let $\bM$ be an NQC$/U$ moduli b-divisor,
that is, a finite non-negative $\mR$-linear combination of nef$/U$
$\mathbb{Q}$-Cartier b-divisors. Denote its trace on $X$ by $\bM_X$.

Suppose that the adjoint foliated structure
\[
    \mathfrak{A}/U \coloneq (X,\cF,B,\bM,t)/U
\]
is $\varepsilon$-lc (resp.\ $\varepsilon$-klt), that its generalised
boundary $B+\bM_X$ is big$/U$, and that
\[
    K_{\mathfrak{A}}
    = tK_{\cF}+(1-t)K_X+B+\bM_X
    \sim_{\mR,U} 0.
\]
Then there exists an effective $\mR$-divisor $\Delta$ on $X$, big$/U$,
such that $(X,\Delta)$ is $\varepsilon$-lc
(resp.\ $\varepsilon$-klt) and
\[
    K_X+\Delta \sim_{\mR,U} 0.
\]
In particular, $X$ is of Fano type$/U$.
\end{theorem}
\begin{proof}
    Proof is verbatim as the algebraically integrable case in \cite[Theorem $9.2$]{M7}. 
    We need the existence and termination of MMP with scaling, which we have by Theorem \ref{termination} and Lemma \ref{pseff} to produce a $\Delta\geq 0$ such that $K_{X}+\Delta\sim 0$ and Lemma \ref{pr: sing underlying} to conclude that $(X,\Delta)$ is $\epsilon$-lc .
\end{proof}

	\bibliographystyle{alpha}
	\bibliography{bib.bib}

\end{document}